\documentclass[reqno,11pt]{amsart}
\usepackage[T1]{fontenc}
\usepackage{lmodern}
\usepackage[letterpaper,hmargin=1.25in,vmargin=0.9in]{geometry}
\usepackage{microtype}
\usepackage{amsmath,amssymb,mathtools}
\usepackage{enumitem}
\usepackage{graphicx}
\usepackage[section]{placeins}
\usepackage{booktabs}
\usepackage{array}
\usepackage[hidelinks]{hyperref}

\newtheorem{theorem}{Theorem}[section]
\newtheorem{lemma}[theorem]{Lemma}
\newtheorem{proposition}[theorem]{Proposition}
\newtheorem{corollary}[theorem]{Corollary}
\theoremstyle{definition}

\theoremstyle{remark}

\DeclareMathOperator{\area}{area}
\DeclareMathOperator{\conv}{conv}

\DeclareMathOperator{\GL}{GL}
\newcommand{\Z}{\mathbb Z}
\newcommand{\R}{\mathbb R}

\newcommand{\AH}{A_{\mathrm H}}
\newcommand{\AP}{A_{\mathrm P}}
\newcommand{\Bfun}{B}
\newcommand{\Gfun}{G}
\newcommand{\CH}{C_{\mathrm H}}
\newcommand{\CP}{C_{\mathrm P}}
\newcommand{\doi}[1]{\href{https://doi.org/#1}{DOI: #1}}
\newcommand{\preprint}[2]{\href{https://arxiv.org/abs/#1v#2}{arXiv:#1v#2}}
\graphicspath{{figures/}}

\title[Sharp planar covering-minima bounds]{Sharp Area Bounds for the Covering Minima of Symmetric Planar Convex Bodies}
\author{Fei Xue}
\author{Xiaoya Zhou}
\address[Fei Xue and Xiaoya Zhou]{School of Mathematical Sciences,
Nanjing Normal University, Nanjing 210046, China}
\email[Fei Xue]{05429@njnu.edu.cn}
\thanks{Corresponding author: Fei Xue.}
\date{17 December 2026}
\hypersetup{
pdftitle={Sharp Area Bounds for the Covering Minima of Symmetric Planar Convex Bodies},
pdfauthor={Fei Xue and Xiaoya Zhou},
pdfsubject={Sharp least-area profile for two fixed planar covering minima},
pdfkeywords={covering minima, lattice width, covering radius, lattice covering}
}

\begin{document}
\begin{abstract}
Schnell proved that $\mu_1(K)\mu_2(K)\area K\ge3/4$ for every planar
convex body $K$ with respect to $\Z^2$. For origin-symmetric bodies
we determine the sharp lower bound at each prescribed ratio of the
covering minima. Normalize $\mu_1(K)=1$ and write $r=\mu_2(K)\in[1,2]$.
The minimum area is
\[
\begin{cases}
r^{-2},&1\le r\le4/3,\\
(5-3r)/(4(2-r)^2),&4/3\le r\le7/5,\\
(2r-1)^{-1},&7/5\le r\le3/2,\\
1/2,&3/2\le r\le2.
\end{cases}
\]
We classify all minimizers up to lattice equivalence. On
$4/3<r<3/2$ the sharp product bound reaches its maximum $7/9$
at $r=7/5$, where the minimizers change from hexagons to
parallelograms. At this ratio there is exactly one class of each.
A family with fixed covering minima and strictly concave area
joins the two representatives.
The proof uses an inscribed lattice tile and a contact principle
for finite shadow systems. We also obtain the optimal bound on
the distance of $r$ from $\{4/3,3/2\}$ in terms of the deficit
in Schnell's inequality.
\end{abstract}
\maketitle

\section{Introduction and the least-area profile}
\label{sec:introduction}

How small can the area of a planar convex body be if we prescribe
both its lattice width and its covering radius? We answer this
question for centrally symmetric bodies and classify all minimizers.

For a convex body $C\subset\R^n$, a full-rank lattice $\Lambda$
and $1\le i\le n$, the $i$th covering minimum $\mu_i(C,\Lambda)$ is the infimum of
the scales $t>0$ for which every affine subspace of dimension $n-i$
meets $tC+\Lambda$ (Kannan and Lov\'asz~\cite{KannanLovasz1988}).
Gonz\'alez Merino and Schymura~\cite{GonzalezMerinoSchymura2017}
conjectured that $\operatorname{vol}_n(C)\prod_{i=1}^n\mu_i(C,\Lambda)$
is at least $(n+1)\det\Lambda/2^n$. A recent manuscript~\cite{R195}
reports counterexamples in sufficiently high dimensions, even for
Euclidean balls.

In the plane, Schnell~\cite{Schnell1995} proved the sharp inequality
\[
 \mu_1(C,\Lambda)\mu_2(C,\Lambda)\area C\ge\tfrac34\det\Lambda
\]
and classified its equality cases. When the ratio $\mu_2/\mu_1$ rules out
equality, how much can the constant $3/4$ be increased?

A simultaneous linear change of coordinates preserves the covering
minima and the ratio $\area C/\det\Lambda$. We may therefore take
$\Lambda=\Z^2$ and omit it from the notation. Since translations
also preserve the minima, we place the center of symmetry at the origin
and write $K=-K\subset\R^2$.

Write $e_1,e_2$ for the standard basis and put
\[
h_K(z)=\max_{x\in K}\langle z,x\rangle,
\qquad w_K(z)=h_K(z)+h_K(-z).
\]
Thus $w_K(z)=2h_K(z)$. The first covering minimum is the reciprocal
of the lattice width and the second is the covering radius. Explicitly,
\begin{align*}
w(K)&=\min_{z\in\Z^2\setminus\{0\}}w_K(z),
&\mu_1(K)&=\frac1{w(K)},\\
\mu_2(K)&=\inf\{t>0:tK+\Z^2=\R^2\}.
\end{align*}
Both minima satisfy $\mu_i(tK)=t^{-1}\mu_i(K)$ for $t>0$.
Moreover,
\begin{equation}
1\le\frac{\mu_2(K)}{\mu_1(K)}\le2.
\label{eq:ratio-range}
\end{equation}
The lower bound follows from the definitions. The upper bound is
due to Averkov and Wagner~\cite[Theorem~2.5]{AverkovWagner2012}.

We therefore normalize $\mu_1(K)=1$ and consider
\begin{equation}
M(r)=\inf\{\area K:K=-K,\ \mu_1(K)=1,\ \mu_2(K)=r\},
\qquad1\le r\le2.
\label{eq:def-M}
\end{equation}

Three classical inequalities give the initial lower bound
\begin{equation}
M(r)\ge\max\left\{\frac1{r^2},\frac3{4r},\frac12\right\}.
\label{eq:classical-envelope}
\end{equation}
The first bound follows by integrating the covering multiplicity
of $rK+\Z^2$, and the second is Schnell's inequality. The third is
the symmetric width--area inequality of Makai~\cite[Theorem~3]{Makai1978},
who relates it to Mahler's polar inequality~\cite{Mahler1974}.
Rescaled lattice tiles attain the first bound for $1\le r\le4/3$.
For $3/2\le r\le2$ the last bound is attained by the parallelograms in
Averkov and Wagner~\cite[Theorem~2.4\textup{(IV)} and Lemma~6.1]{AverkovWagner2012}.
It remains to determine the sharp improvement over $3/(4r)$
on $4/3<r<3/2$.

\begin{theorem}
\label{thm:main}
The least-area profile is
\begin{equation}
M(r)=
\begin{cases}
r^{-2},&1\le r\le\dfrac43,\\[3pt]
\dfrac{5-3r}{4(2-r)^2},&\dfrac43\le r\le\dfrac75,\\[6pt]
\dfrac1{2r-1},&\dfrac75\le r\le\dfrac32,\\[5pt]
\dfrac12,&\dfrac32\le r\le2.
\end{cases}
\label{eq:profile}
\end{equation}
Every value in this formula is attained.
\end{theorem}

Two bodies are \emph{lattice equivalent} if one is the image of the
other under a matrix in $\GL(2,\Z)$. For $1\le r\le4/3$, define
\begin{equation}
 \mathcal T_r(u)=\frac1r\conv\left\{
 \pm(1-r/2,u),\ \pm(-r/2,u),\ \pm(1-r/2,u-1)\right\},
 \quad \frac r4\le u\le1-\frac r2.
 \label{eq:left-equality-family}
\end{equation}

\begin{theorem}[All minimizers]
\label{thm:equality}
Up to lattice equivalence, the origin-symmetric bodies with
$\mu_1(K)=1$, $\mu_2(K)=r$ and $\area K=M(r)$ are as follows.
\begin{enumerate}[label=\textup{(\roman*)}]
 \item For $1\le r\le4/3$, the family \eqref{eq:left-equality-family}
       gives each class once. Its members are parallelograms for $r=1$
       and hexagons for $r>1$. At $r=4/3$ there is only one class.
 \item For $4/3<r<7/5$, there is one class of hexagons.
 \item At $r=7/5$ there is one class of hexagons and one of parallelograms.
 \item For $7/5<r<3/2$, there is one class of parallelograms.
 \item For $3/2\le r\le2$, there is one class, represented by
       $\tfrac12\conv\{\pm(1,2-r),\pm(0,1)\}$.
\end{enumerate}
\end{theorem}

The hexagon and parallelogram in the middle interval are represented
by $r^{-1}\CH(r/2)$ and $r^{-1}\CP(r/2)$, respectively, with $\CH$ and
$\CP$ defined in
\eqref{eq:hexagon-candidate}--\eqref{eq:parallelogram-candidate}.

For each $4/3<r<3/2$, Lemma~\ref{lem:middle-candidates} gives,
after rescaling, a family joining these two bodies with both covering
minima fixed. Area is strictly concave in the family parameter. Thus
at $r=7/5$ the endpoints have equal area and every intermediate
body has strictly larger area.

\begin{figure}[htbp]
\centering
\includegraphics[width=\linewidth]{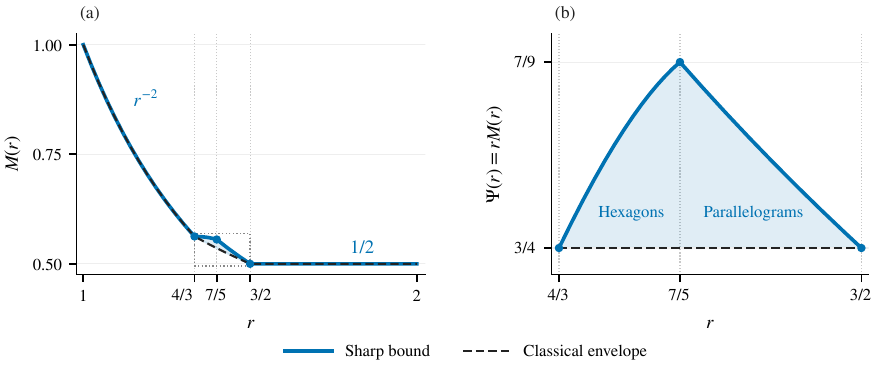}
\caption{The least-area profile $M(r)$ and the classical lower envelope
in \eqref{eq:classical-envelope}. On the right, $\Psi(r)=rM(r)$ rises from $3/4$ to $7/9$
at $r=7/5$ and falls back to $3/4$.}
\label{fig:profile}
\end{figure}

By homogeneity, Theorem~\ref{thm:main} gives the sharp bounds
\[
 \area K\ge\frac{M(r)}{\mu_1(K)^2},\qquad
 \mu_1(K)\mu_2(K)\area K\ge\Psi(r):=rM(r),\qquad
 r=\frac{\mu_2(K)}{\mu_1(K)}.
\]
The minimum of $\Psi$ is $3/4$, attained only at $r=4/3$ and $r=3/2$.
Between these ratios the largest improvement occurs exactly where
the two classes of minimizers coexist (Figure~\ref{fig:profile}).
Indeed, on the two open middle branches the derivatives of $\Psi$ are
\[
 \frac{10-7r}{4(2-r)^3}>0
 \quad\text{and}\quad -\frac1{(2r-1)^2}<0,
 \qquad\text{respectively}.
\]
Thus $\Psi(7/5)=7/9$ exceeds Schnell's constant by $1/36$.
Corollary~\ref{cor:product-ratio-control} gives the optimal bound on the
distance of $r$ from $\{4/3,3/2\}$ in terms of the product deficit.

\subsection*{Outline of the proof}
Scale the body to covering radius one. F\'ary's theorem gives an
inscribed tile for the same lattice. Its width can fall short of the
prescribed value in only three directions. In each such direction
we retain one opposite pair of points witnessing the required width.
The resulting polygon has at most twelve generating points.
Related descriptions of inclusion-minimal covering bodies and criteria
for lattice coverings appear in Codenotti, Freyer, and
Krivoku\'ca~\cite{CodenottiFreyerKrivokuca2026} and Lian and
Xue~\cite{LianXue2026}.

With two deficient directions, we fix the tile. The two pairs of
witnesses can then vary independently on their width lines.
The only interior minima that can attain our bound have simultaneous
contact on two outer edges. Fixing the sum of the two tile parameters then gives
the one-parameter family above.

With three deficient directions, varying the witnesses changes several
boundary arcs at once. We therefore fix the witnesses and move the tile.
Its two generating triangles translate in opposite directions.
Each line in parameter space gives a shadow system with speeds
$1,-1,0$. Its area is convex and piecewise affine. Shadow systems go back to Rogers and
Shephard~\cite{RogersShephard1958} and Shephard~\cite{Shephard1964}.
Chen, Li, Xi, and Xu~\cite{ChenLiXiXu2026} used a shadow flow
in their work on the three-dimensional Mahler conjecture.

The key is to choose an extreme point of the set of minimizing
parameters. At an interior choice, contacts with actual edges impose
two independent equations (Proposition~\ref{prop:finite-shadow-contact}).
This leaves at most eight vertices. In the octagonal case all twelve
labels lie on the boundary, so we can compute the area while keeping
the collinear labels. One of the resulting orders leads to a new
inscribed tile with fewer deficient directions.

Section~\ref{sec:reduction} gives the reduction. Section~\ref{sec:lower-deficiency}
treats one and two deficient directions and constructs the extremizers.
Sections~\ref{sec:structure} and~\ref{sec:terminal-areas} handle three
directions. Section~\ref{sec:sharpness} classifies the outer minimizers,
passes from the selected minimizing parameters to all equality cases,
and proves the deficit estimate.

\section{A lattice-tiling kernel and three width witnesses}
\label{sec:reduction}

We first put the covering condition into a form that is compatible with
the fixed lattice.  A two-parameter tiling kernel then identifies the only
three width constraints that can be deficient.  We give the normal form
also on its boundary, since parallelogram kernels occur in the reduction.

\subsection{The F\'ary kernel in fixed-lattice coordinates}

Let
\begin{equation}
 \mathcal F=\{(x,y):0\le x,y\le1/2,\ x+y\ge1/2\},
 \qquad H_p=\conv\{\pm p,\pm(p-e_1),\pm(p-e_2)\}.
 \label{eq:fary-chamber}
\end{equation}
We call $\mathcal F$ the F\'ary chamber.  Its interior parametrizes
strict hexagons. Its boundary parametrizes parallelograms, with redundant
or coincident labels retained in the displayed formula.
Throughout the geometric arguments we write
\[
 A=p,\qquad B=p-e_1,\qquad C=p-e_2,
 \qquad a=-A,\quad b=-B,\quad c=-C.
\]
These are the \emph{kernel labels}. A label names a generating point,
which need not be a vertex of a larger convex hull.

\begin{lemma}[Fixed-lattice normal form]
\label{lem:fary-kernel}
If $C_0=-C_0$ is a planar convex body and $C_0+\Z^2=\R^2$,
a transformation in $\GL(2,\Z)$
puts an inscribed lattice-tiling kernel in the form $H_p$ with
$p\in\mathcal F$.  Conversely, for every $p\in\mathcal F$,
\[
 \area H_p=1,\qquad H_p+\Z^2\text{ tiles }\R^2.
\]
Here tiling means covering with pairwise disjoint interiors.
\end{lemma}

\begin{proof}
F\'ary's theorem~\cite[Section~III, Lemma~1, p.~158]{Fary1950}
gives an inscribed translate $t+H\subset C_0$ of a centrally symmetric
hexagon or parallelogram whose translates by the \emph{same} lattice
$\Z^2$ tile the plane.  Choose the centre of $H$ to be the origin.
For $q\in H$, both $t+q$ and $-t+q$ belong to $C_0$, by symmetry.
Their midpoint gives $H\subset C_0$.  Integration of the tiling
multiplicity over a fundamental square gives $\area H=1$.

Suppose first that $H$ is a strict hexagon, with counterclockwise vertices
\[
q_1,q_2,q_3,-q_1,-q_2,-q_3.
\]
Its tiling is edge-to-edge.
Indeed, along an edge only opposite parallel edges of neighbouring tiles
can occur.  If two such edges met in its relative interior, their interior
angles there would be $\alpha$ and $\beta$, the two endpoint angles of
the original edge.  The three angles at consecutive vertices of a centrally symmetric
strict hexagon satisfy $\alpha+\beta+\gamma=2\pi$, with $\gamma<\pi$.
Thus $\alpha+\beta>\pi$, forcing overlap on the outer side of the edge.
Local finiteness and the covering condition exclude a gap.  Consequently
the whole opposite edge is matched, and
\[
 u=q_1+q_2\in\Z^2,\qquad v=q_2+q_3\in\Z^2.
\]
These vectors form a lattice basis, since
\[
 \det(u,v)=\det(q_1,q_2)+\det(q_2,q_3)+\det(q_1,q_3)
            =\area H=1.
\]

Send $u,v$ to $e_1,e_2$ and write the image of $q_2$
as $p=(x,y)$.  The resulting boundary word is
\begin{equation}
 R_1=e_1-p,\ R_2=p,\ R_3=e_2-p,\ R_4=p-e_1,\ R_5=-p,\ R_6=p-e_2.
 \label{eq:kernel-boundary-word}
\end{equation}
Its signed area is one, since $\det(u,v)=1$, so the word is
counterclockwise.  Its three successive turn
determinants, starting at $R_2$ and repeated at opposite labels, are
$2x+2y-1$, $1-2y$, and $1-2x$.  Their nonnegativity gives
$p\in\mathcal F$.

For a parallelogram, the tiling need not be edge-to-edge.
The lattice-tiling classification in Averkov and
Wagner~\cite[Proposition~3.3]{AverkovWagner2012} gives, after a
unimodular map,
\[
 H=\tfrac12\conv\{\pm(-\alpha-1,1),\pm(1-\alpha,1)\},
 \qquad0\le\alpha<1.
\]
Interchanging coordinates gives $H_p$ with
$p=(1/2,(1-\alpha)/2)\in\mathcal F$, including the parallelogram
vertices and redundant edge labels. This treats the degenerate case
without imposing an edge-to-edge tiling.

For the converse put $s=x+y$.  Substituting
\eqref{eq:kernel-boundary-word}, every left-side determinant of a labelled
edge against a remaining label is one of
\[
 2s-1,\quad 2x,\quad 2y,\quad 1-2x,\quad 1-2y,\quad 2(1-s).
\]
All are nonnegative on $\mathcal F$.  The word therefore traces the
convex hull, allowing redundant labels.  Its area is
\[
 \det(R_1,R_2)+\det(R_2,R_3)+\det(R_3,R_4)
 =y+x+(1-x-y)=1.
\]
The points $\pm e_1,\pm e_2,\pm(e_1-e_2)$ are the midpoints of the
labelled edges of $2H_p$, hence lie on its boundary.  A zero-length edge
has the same midpoint at a vertex.  The three half-widths of $H_p$ are
$1-x$, $1-y$, and $s$, all at most one.  An interior lattice point
$(m,n)$ of $2H_p$ must therefore satisfy
\[
 |m|<2(1-x)\le2,\qquad |n|<2(1-y)\le2,
 \qquad |m+n|<2s\le2.
\]
In particular, $|m|,|n|,|m+n|<2$, so any nonzero candidate is one
of the six boundary points just listed. Hence $\operatorname{int}(2H_p)\cap\Z^2=\{0\}$,
which proves that the translates of $H_p$ have disjoint interiors.
Their area one gives covering almost everywhere.  Their locally finite
union is closed, so the covering is everywhere.
\end{proof}

\begin{lemma}[Kernel widths]
\label{lem:kernel-widths}
For $p=(x,y)\in\mathcal F$, the half-widths of $H_p$ in directions
$e_1,e_2,e_1+e_2$ are $1-x,1-y,x+y$.  Every nonzero integer direction
outside $\{\pm e_1,\pm e_2,\pm(e_1+e_2)\}$ has half-width at least one.
\end{lemma}

\begin{proof}
For $z=(m,n)$,
\[
 h_{H_p}(z)=\max\{|mx+ny|,|mx+ny-m|,|mx+ny-n|\}.
\]
This gives the three formulas.  If the maximum were less than one,
the triangle inequality would give $|m|,|n|<2$.
Among the nonzero possibilities in $\{-1,0,1\}^2$, only
$\pm(e_1-e_2)$ remain beyond the stated directions.  For these,
$\max\{|x-y-1|,|x-y+1|\}\ge1$.
\end{proof}

\begin{lemma}[Kernel symmetries]
\label{lem:kernel-symmetry}
The lattice maps
\[
 R=\begin{pmatrix}-1&-1\\1&0\end{pmatrix},\qquad
 J=\begin{pmatrix}0&1\\1&0\end{pmatrix}
\]
send $H_p$ to $H_{\rho(p)}$ and $H_{\tau(p)}$, respectively, where
$\rho(x,y)=(1-x-y,x)$ and $\tau(x,y)=(y,x)$.
The parameter maps $\rho$ and $\tau$ preserve $\mathcal F$ and
permute the three distinguished half-widths.
\end{lemma}

\begin{proof}
Apply the matrices to the six labels in \eqref{eq:kernel-boundary-word}.
Both parameter maps permute $x,y,1-x-y$, which lie in $[0,1/2]$
precisely when $p\in\mathcal F$. The half-width triples become $(x+y,1-x,1-y)$ and $(1-y,1-x,x+y)$.
The resulting cycle and transposition generate all permutations.
\end{proof}

\subsection{The finite reduction and the relaxed family}

For the middle interval set
\begin{equation}
 h=r/2\in[2/3,3/4],\qquad \widehat K=rK.
 \label{eq:normalized-data}
\end{equation}
Thus $\mu_2(\widehat K)=1$ and $w(\widehat K)=2h$.
The infimum defining $\mu_2$ is attained since the continuous distance
to the nearest lattice point in the norm with unit ball $K$ attains
its maximum on a fundamental square.

\begin{proposition}[Twelve-point reduction]
\label{prop:twelve-point-reduction}
After a lattice transformation, $\widehat K$ contains a polygon
\begin{equation}
 P=\conv\{H_p,\pm(h,t),\pm(v,h),\pm(u,h-u)\},\qquad p\in\mathcal F,
 \label{eq:twelve-point-polygon}
\end{equation}
with $\mu_2(P)=1$ and $w(P)=2h$.  Thus it suffices to bound the area
of polygons of this form.
\end{proposition}

\begin{proof}
Choose $H_p\subset\widehat K$ by Lemma~\ref{lem:fary-kernel}.
The half-width of $\widehat K$ in every nonzero integer direction
is at least $h$. Thus each of the three levels $X_1=h$, $X_2=h$, and $X_1+X_2=h$
meets $\widehat K$.  One can obtain such a point by scaling a support
point towards the origin.  Choose the three points in
\eqref{eq:twelve-point-polygon} there.  For a direction in which $H_p$
already has half-width at least $h$, choose the witness in $H_p$ itself.
Then $P\subset\widehat K$, and Lemma~\ref{lem:kernel-widths} gives
$w(P)\ge2h$.  Inclusion gives the reverse inequality.  Similarly the
inscribed tiling kernel gives $\mu_2(P)\le1$, whereas inclusion in
$\widehat K$ gives $\mu_2(P)\ge1$.
\end{proof}

We call the added points \emph{width witnesses}. They lie on the
prescribed width levels, which may cut through the polygon.
The twelve labels need not give twelve vertices. Labels can coincide
or lie on edges or in the interior. We determine their boundary order
only when computing area.

We now allow arbitrary real witness parameters $t,v,u$ in
\eqref{eq:twelve-point-polygon}. These \emph{relaxed polygons} satisfy
$w(P)\ge2h$ and $\mu_2(P)\le1$. Either inequality may be strict.
Call a distinguished direction \emph{deficient} when its kernel
half-width is strictly less than $h$.  Polygons with zero, one, two, or
three deficient directions are called Type~0, I, II, or III, respectively.
Throughout, the type refers to the chosen kernel $H_p$ and the threshold
$h$.  By Lemma~\ref{lem:kernel-widths}, the three deficiency tests are
\begin{equation}
 \begin{array}{c|ccc}
 \text{direction}&e_1&e_2&e_1+e_2\\ \hline
 \text{deficiency condition}&x>1-h&y>1-h&x+y<h.
 \end{array}
 \label{eq:deficiency-tests}
\end{equation}
Equality in a test is nondeficient. Thus the type depends only on $p$
and $h$, even if one pair witnesses two directions. For a lower bound
we may delete all pairs in nondeficient directions, since the smaller
hull still satisfies both relaxed constraints.

The symmetries in Lemma~\ref{lem:kernel-symmetry} permute these three
tests.  Applying such a lattice map to the entire polygon, we may put
the deficient direction of Type~I at $e_1$, and the two deficient
directions of Type~II at $e_1,e_2$.  The corresponding regions in $\mathcal F$ are
\begin{equation}
 \begin{array}{c|c|l}
 \text{type}&\text{deficient directions}&\text{parameter conditions}\\ \hline
 0&\text{none}&h=2/3,\quad p=(1/3,1/3)\\
 \mathrm I&e_1&x>1-h,\quad y\le1-h,\quad x+y\ge h\\
 \mathrm {II}&e_1,e_2&x,y>1-h,\quad x+y\ge h\\
 \mathrm {III}&e_1,e_2,e_1+e_2&x,y>1-h,\quad x+y<h.
 \end{array}
 \label{eq:type-parameter-ranges}
\end{equation}
The Type~0 assertion follows because the three kernel half-widths sum
to two.  The other placements of the deficient directions are the
images of the displayed Type~I and II regions under the same symmetries.

\begin{figure}[tbp]
\centering
\includegraphics[width=\linewidth]{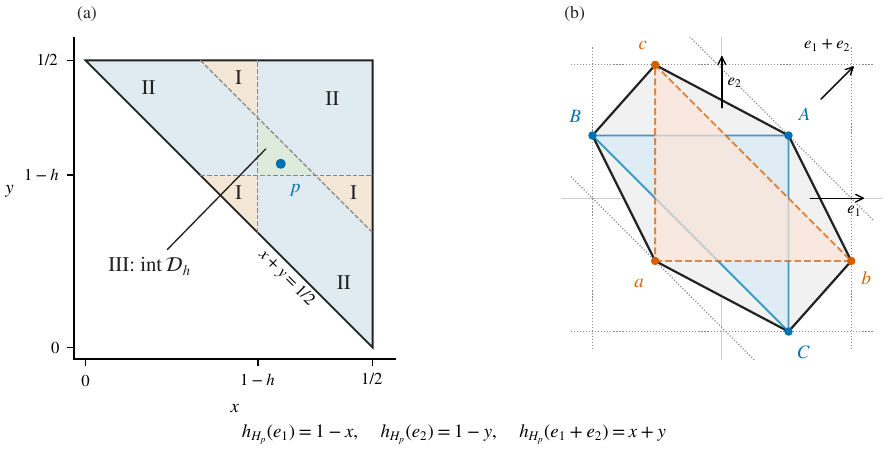}
\caption{The Type partition of the F\'ary chamber at $h=7/10$ and
an associated Type~III kernel.  The central triangle $\mathcal D_h$ has Type~II
on its open edges and Type~I at its vertices.}
\label{fig:kernel-chamber}
\end{figure}

For $h>2/3$, Type~III occupies the interior of the triangle
\begin{equation}
 \mathcal D_h=\{(x,y):x,y\ge1-h,\ x+y\le h\}.
 \label{eq:structure-domain}
\end{equation}
Indeed, $\mathcal D_h\subset\mathcal F$ since $x,y\le2h-1\le1/2$ and
$x+y\ge2(1-h)\ge1/2$. Its open edges have Type~II, and its vertices
have Type~I. At $h=2/3$ the triangle reduces to the Type~0 point.
Figure~\ref{fig:kernel-chamber} illustrates the partition.

We shall need the Type~II estimate on the entire open edge $x+y=h$.
In Type~III, either the minimizing parameter can reach an edge of
$\mathcal D_h$ or we must estimate an interior minimum. Even in the
latter case a change of the inscribed kernel can bring us back to this
same Type~II edge.

\subsection{The two candidate areas and shadow systems}

The two area functions that will survive the reduction are
\begin{equation}
 \AH(h)=\frac{h^2(5-6h)}{4(1-h)^2},\qquad
 \AP(h)=\frac{4h^2}{4h-1}.
 \label{eq:candidate-areas}
\end{equation}
They are the areas of the candidate bodies
\begin{align}
 \CH(h)&=\conv\{\pm(h/2,h/2),\pm(-c_h,h),\pm(h,-c_h)\},
 &c_h&=\frac{h(2h-1)}{2(1-h)},\label{eq:hexagon-candidate}\\
 \CP(h)&=\conv\{\pm(t_h,t_h),\pm(h,-h)\},
 &t_h&=\frac{h}{4h-1}.\label{eq:parallelogram-candidate}
\end{align}
Their difference is
\begin{equation}
 \AH(h)-\AP(h)
 =\frac{10h^2(h-7/10)(3/4-h)}{(1-h)^2(4h-1)}.
 \label{eq:AH-AP}
\end{equation}
Thus $\AH<\AP$ for $h<7/10$ and $\AP<\AH$ for $7/10<h<3/4$.
At $7/10$ the two areas agree, whereas at $3/4$ the two bodies
themselves coincide. Our target in this normalization is
\begin{equation}
 \area P\ge a_h,\qquad a_h:=\min\{\AH(h),\AP(h)\}.
 \label{eq:target}
\end{equation}
Dividing by $4h^2$ gives the middle branches in \eqref{eq:profile}.
Lemma~\ref{lem:middle-candidates} realizes both candidates in a single
family with width $2h$ and covering radius one.

For the direct estimates put
\[
 \Bfun(h)=3h-1,\qquad \Gfun(h)=h(3-2h).
\]
The elementary identities
\begin{align}
 \Bfun(h)-\AH(h)&=
 \frac{(3h-2)^2(2h-1)}{4(1-h)^2}\ge0,
 \label{eq:B-AH}\\
 \Gfun(h)-\AP(h)&=
 \frac{h(3-4h)(2h-1)}{4h-1}\ge0
 \label{eq:G-AP}
\end{align}
show that either comparison bound is sufficient wherever it applies.

The table indicates which variables remain free in each estimate.
For Type~III we first dispose of witnesses outside the open segments
specified in Section~\ref{sec:structure}. Each bound concerns the
relaxed polygon with the indicated kernel.
\begin{center}
\begin{tabular}{@{}clll@{}}
\toprule
Type & Variables in the comparison & Lower bound & Reference \\
\midrule
$0$ & No added pairs needed & $1$ at $h=2/3$ & Lemma~\ref{lem:fary-kernel}\\
I & Vary one pair, fix kernel & $\Bfun(h)$ & Lemma~\ref{lem:type-I}\\
II & Vary two pairs, fix kernel & $a_h$ & Theorem~\ref{thm:type-II}\\
III & Vary kernel, fix three pairs & $a_h$ & Theorem~\ref{thm:type-III}\\
\bottomrule
\end{tabular}
\end{center}

We finish with the classical convexity fact used in the structural
selection.  A finite \emph{shadow system} is the convex hull of points
moving at fixed speeds in one common direction.  Convexity of volume along such systems is due to Rogers and
Shephard~\cite{RogersShephard1958} and Shephard~\cite{Shephard1964}.
The planar case below also records the affinity used at actual contacts.

\begin{lemma}[Shadow-system area convexity]
\label{lem:parallel-motion}
Let finitely many points move as $v_i(t)=v_i+t\lambda_i\theta$, with
fixed $\theta\ne0$ and real $\lambda_i$.  The area of their convex hull
is a convex function of $t$.  On any interval with a fixed cyclic list of
vertex labels, the area is affine in $t$.
\end{lemma}

\begin{proof}
Projection onto $\theta^\perp$ is fixed.  On a fixed fibre, convex
combinations of the moving labels have height affine in $t$, and the
set of admissible coefficients is independent of $t$.  The upper endpoint
is their maximum, and the lower endpoint their minimum.  The fibre length
is consequently convex.  Integrating these lengths proves area convexity.
For a fixed vertex word the shoelace formula has no quadratic term,
because every such term contains $\det(\theta,\theta)=0$.
\end{proof}

\section{One and two deficient directions}
\label{sec:lower-deficiency}

Throughout this section $2/3\le h\le3/4$. After the one-pair
estimate we turn to Type~II. The middle part of the boundary gives
a direct lower bound whenever it contains a kernel contact. On the
remaining two outer edges, simultaneous contact leads to the
one-parameter family in Lemma~\ref{lem:middle-candidates}.

\subsection{One witness pair and Type I}

\begin{lemma}[One witness pair]
\label{lem:one-pair}
Let $p=(x,y)$ lie in the F\'ary chamber and put
$R_t=\conv(H_p,\pm(h,t))$.  For every $t\in\R$,
\begin{equation}
 \area R_t\ge h+x.
 \label{eq:one-pair-area}
\end{equation}
\end{lemma}

\begin{figure}[htbp]
\centering
\includegraphics[width=\linewidth]{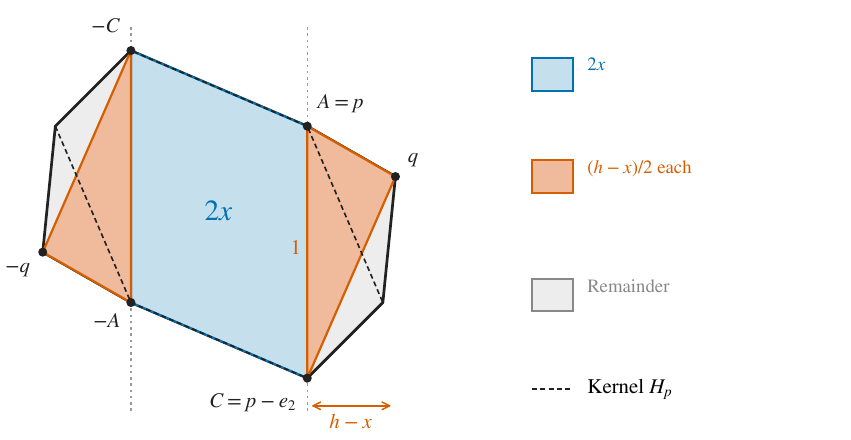}
\caption{The central parallelogram has area $2x$, and each orange
triangle has area $(h-x)/2$.  The grey remainder is omitted from the lower bound.}
\label{fig:one-pair-decomposition}
\end{figure}

\begin{proof}
If $x=0$, the kernel alone gives $\area R_t\ge1>h$.
Suppose $x>0$ and write $A=p$, $C=p-e_2$, and $q=(h,t)$.
The parallelogram
$\conv\{\pm A,\pm C\}$ has area $2x$ and lies in the strip
$-x\le X_1\le x$.  The triangle $\conv\{A,C,q\}$ has area
$(h-x)/2$ and lies in $x\le X_1\le h$. Its opposite lies in the
opposite strip.  These regions have disjoint interiors and are
contained in $R_t$, giving $2x+(h-x)=h+x$.
Figure~\ref{fig:one-pair-decomposition} shows this comparison.
\end{proof}

\begin{lemma}[One deficient direction]
\label{lem:type-I}
Every Type~I relaxed polygon satisfies $\area P\ge\Bfun(h)$.
\end{lemma}

\begin{proof}
Use the Type~I representative in \eqref{eq:type-parameter-ranges}.
Then $y\le1-h$ and $x+y\ge h$, so $x\ge2h-1$.
Retain only the witness pair on $X_1=h$ and its opposite.  The resulting
subpolygon has area at least $h+x\ge3h-1$ by
Lemma~\ref{lem:one-pair}.
\end{proof}

\subsection{Type II: support sectors and the actual boundary}

The Type~II representative in \eqref{eq:type-parameter-ranges} has
\begin{equation}
 1-h<x,y\le\frac12,\qquad s:=x+y\ge h.
 \label{eq:type-II-chamber}
\end{equation}
We include $s=h$ for the kernel replacement in Type~III.
We discard the third witness pair, since the kernel already has
half-width $s\ge h$ in that direction.

We therefore need at most ten generating labels, consisting of the six
kernel labels and two witness pairs. Recall the notation
\[
 A=p,\quad B=p-e_1,\quad C=p-e_2,\qquad
 a=-A,\quad b=-B,\quad c=-C,
\]
and put $L=2h-1$.  Our target is
$\area P\ge\min\{\AH(h),\AP(h)\}$, the assertion of
Theorem~\ref{thm:type-II} below.

If $x=1/2$ or $y=1/2$, Lemma~\ref{lem:one-pair}, with coordinates
interchanged when necessary, gives
$\area P\ge h+1/2\ge\Bfun(h)$. We next estimate the area contributed
by a witness on $X_1=h$ outside the open segment $-h<t<0$.
The same estimates apply to the second witness by symmetry.

\begin{lemma}[The outer sectors for Type II]
\label{lem:type-II-outer}
Under \eqref{eq:type-II-chamber}, let
$R_t=\conv(H_p,\pm(h,t))$.  Then
\begin{equation}
 t\ge0\ \Longrightarrow\ \area R_t\ge\Gfun(h),
 \qquad
 t\le-h\ \Longrightarrow\ \area R_t\ge\AP(h).
 \label{eq:one-pair-outer}
\end{equation}
If $x,y<1/2$, equality in the second bound forces
$t=-h$, $x=y=t_h$, and $R_t=\CP(h)$.
\end{lemma}

\begin{figure}[htbp]
\centering
\includegraphics[width=\linewidth]{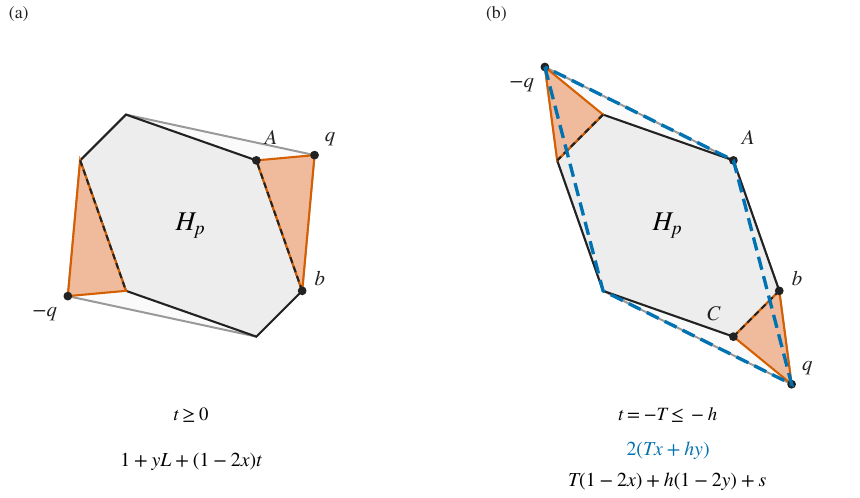}
\caption{The outer sectors for Type~II. In (a), two caps added to the
kernel give $\Gfun$. In (b), the dashed parallelogram and the kernel
with its orange caps give two bounds whose maximum gives $\AP$.}
\label{fig:one-pair-sectors}
\end{figure}

\begin{proof}
If $x=1/2$, Lemma~\ref{lem:one-pair} gives
$\area R_t\ge h+1/2$, which implies both bounds since
\[
 h+1/2-\Gfun(h)=2(h-1/2)^2,\qquad
 h+1/2-\AP(h)=\frac{h-1/2}{4h-1}.
\]
This covers in particular the case $C=b$.
For $x<1/2$ the segment $[C,b]$ has positive length.
Figure~\ref{fig:one-pair-sectors} shows the two comparisons.
If $t\ge0$, the opposite triangular caps over the kernel edges
$[b,A]$ and $[B,a]$ have total area
\[
 yL+(1-2x)t\ge L(1-h)=\Gfun(h)-1.
\]
Their interiors lie outside the kernel, so adding its area one proves
the first assertion.

If $t=-T$ with $T\ge h$, the parallelogram
$\conv\{\pm A,\pm(h,-T)\}$ gives
$\area R_t\ge2(Tx+hy)$.  The opposite caps over the boundary segment $[C,b]$ give the
separate bound
\[
 \area R_t\ge T(1-2x)+h(1-2y)+s.
\]
Indeed, their total area is
$L(1-s)+(T-h)(1-2x)\ge0$.  Both estimates are nondecreasing in $T$.
At $T=h$ they yield
\[
 \area R_t\ge\max\{2hs,\ 2h-Ls\}
 \ge\frac{4h^2}{4h-1}=\AP(h),
\]
because the two affine functions have opposite slopes and agree at
$s=2h/(4h-1)$.

For equality with $x,y<1/2$, both estimates are strictly increasing in
$T$, so $T=h$ and $s=2h/(4h-1)$.
The contained parallelogram $Q=\conv\{\pm A,\pm(h,-h)\}$ already has
area $2hs=\AP(h)$, so $R_t=Q$.
The inclusions $C,b\in Q$ give
\[
 h(1-2y)-xL\le0,\qquad h(1-2x)-yL\le0.
\]
Their sum is $2h-(4h-1)s=0$, so both vanish. Their difference is
$x-y$, giving $x=y=t_h$ and $R_t=\CP(h)$.
\end{proof}

\FloatBarrier

By Lemmas~\ref{lem:one-pair} and~\ref{lem:type-II-outer}, we may
now assume $x,y<1/2$ and restrict both witnesses to the open segments.
Write
\begin{equation}
 D=(h,-T),\qquad e=(S,-h)=-E,\qquad 0<S,T<h,
 \qquad P=\conv(H_p,\pm D,\pm E).
 \label{eq:type-II-supports}
\end{equation}
The excluded corner $S=T=h$ has $D=e=(h,-h)$. In this case
one point witnesses both width directions.

\begin{figure}[htbp]
\centering
\includegraphics[width=\linewidth]{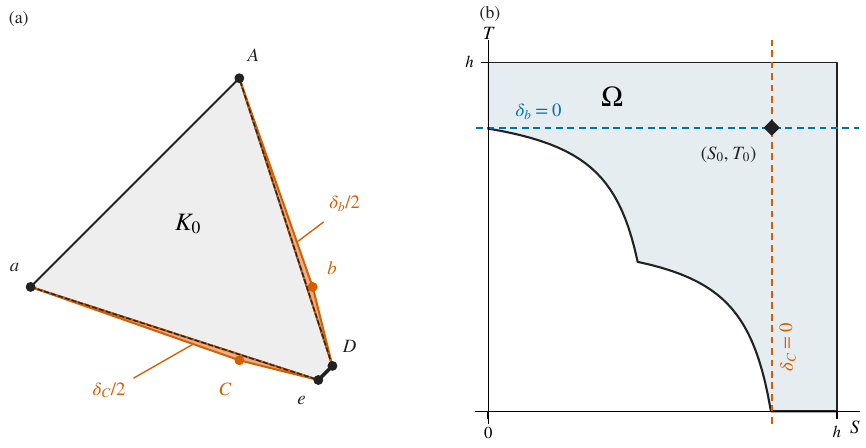}
\caption{The two outer caps and their parameter domain.  In (a), the
caps and their opposites add $(\delta_C)_++(\delta_b)_+$ to the core area.
In (b), $(S_0,T_0)$ is the intersection of $\delta_C=0$ and $\delta_b=0$,
the simultaneous outer-contact point in the shaded region $\Omega$.}
\label{fig:type-II-caps}
\end{figure}

The points $A,D,e$ and their opposites are strict vertices of $P$.
Indeed, $A$ uniquely maximizes $X_1+X_2$ since its value is $s\ge h$,
whereas all witness labels have coordinate sum strictly between $-h$
and $h$, and the other kernel labels have sum at most $1-s<s$.
Likewise, $D$ uniquely maximizes $X_1$, and $e$ uniquely maximizes $-X_2$.
Consequently, the core hexagon
\[
 K_0=\conv\{\pm A,\pm D,\pm E\}
\]
is strict and has southeast half-boundary $a,e,D,A$
(Figure~\ref{fig:type-II-caps}(a)).

The remaining labels $C,b$ lie on this side of the line $\R A$, since
\[
 \det(A,C)=-x<0,\quad \det(A,b)=-y<0,
 \quad\det(A,D)<0,\quad\det(A,e)<0.
\]
If visible, $C$ can occur only before $e$ or between $e$ and $D$.
The point $b$ can occur only between $e$ and $D$ or after $D$.  Indeed,
\[
 \det(A-D,C-D)=h-x>0,\qquad
 \det(e+A,b+A)=h-y>0
\]
place $C$ strictly on the inner side of the core edge $DA$ and $b$
strictly on the inner side of $ae$.  If both labels occur between $e$ and $D$, their
order is $C,b$, because $\det(C,b)=1-s>0$.  These facts determine the
actual cyclic boundary after interior labels are omitted, and allow
collinear labels on its edges.

A \emph{middle-chain contact} occurs when $C$ or $b$ lies on the actual
boundary chain from $e$ to $D$, either as a vertex or on an exposed edge.
Such a contact already gives a sufficient bound.

\begin{lemma}[A middle-chain contact]
\label{lem:middle-contact}
Under \eqref{eq:type-II-chamber} and \eqref{eq:type-II-supports}, assume
$x,y<1/2$.  If $C$ or $b$ lies on the actual boundary chain from $e$ to
$D$, then
\begin{equation}
 \area P\ge2h+s-1\ge\Bfun(h).
 \label{eq:middle-contact-bound}
\end{equation}
\end{lemma}

\begin{figure}[htbp]
\centering
\includegraphics[width=\linewidth]{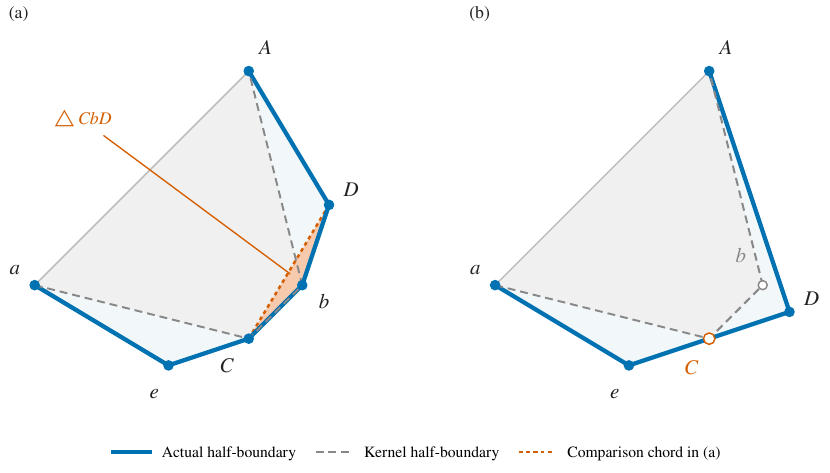}
\caption{In (a), $C$ and $b$ are strict middle vertices. In (b), $C$ is
a collinear contact on the exposed middle edge.  The blue line is the actual half-boundary,
and the grey dashed line is the kernel half-boundary $a,C,b,A$.
The orange comparison chord in (a) cuts off a nonnegative triangle.}
\label{fig:middle-contact}
\end{figure}

\begin{proof}
The kernel half-boundary is $a,C,b,A$, and its determinant sum equals
the full kernel area, namely one.  Central symmetry gives the same rule
for the actual half-boundary of $P$.

Suppose first that $C$ is on the middle chain.  The segment $eC$ is an
exposed edge or subedge, so $b$ lies in its closed inner half-plane.
The increase on the first part of the half-boundary is
\[
 \det(a,e)+\det(e,C)-\det(a,C)
 =h+y-1+\det(C-e,b-e)\ge h+y-1.
\]
The remaining actual chain contains $D$ and encloses the path $C,D,A$.
Replacing a convex boundary arc by its chord cannot increase its
determinant sum.  Its increase over the kernel path $C,b,A$ is therefore
at least
\[
 \det(C,D)+\det(D,A)-\det(C,b)-\det(b,A)=h+x-1.
\]

If only $b$ is on the middle chain, the first part has increase at least
\[
 \det(a,e)+\det(e,b)-\det(a,C)-\det(C,b)=h+y-1.
\]
An additional occurrence of $C$ before $e$ only adds a nonnegative cap.
Since $bD$ is exposed, the last part has increase
\[
 \det(b,D)+\det(D,A)-\det(b,A)
 =h+x-1+\det(D-b,C-b)\ge h+x-1.
\]
In either case the two comparisons partition the kernel half-boundary.
Adding them to its area one proves \eqref{eq:middle-contact-bound}.
Figure~\ref{fig:middle-contact} includes the collinear case.
\end{proof}

\subsection{Two outer caps and their local minima}

We now fix $p$ and vary only the witness parameters $(S,T)$.
The inner-side determinants for the oriented core edge $eD$ are
\begin{align*}
 m_C&=\det(D-e,C-e)=(h-S)(h+y-1)-(h-T)(x-S),\\
 m_b&=\det(D-e,b-e)=(h-S)(h-y)-(h-T)(1-x-S).
\end{align*}
Put
\[
 \Omega=\{(S,T)\in[0,h]^2:m_C\ge0,\ m_b\ge0\}.
\]
Within the open support square, $\Omega$ is precisely the parameter set
for which $eD$ is an actual supporting edge.  The opposite labels $c,B$
lie strictly on its inner side. The two determinants test the only remaining labels.
Outside $\Omega$, the actual middle chain has a $C$- or $b$-vertex,
and Lemma~\ref{lem:middle-contact} applies.

On $\Omega\cap(0,h)^2$, a zero determinant is a contact in the
relative interior of the exposed edge $eD$.  More precisely,
\[
 \begin{aligned}
 m_C=0&\ \Longrightarrow\ C=e+\lambda_C(D-e),&
 \lambda_C&=\frac{x-S}{h-S}=\frac{h+y-1}{h-T}\in(0,1),\\
 m_b=0&\ \Longrightarrow\ b=e+\lambda_b(D-e),&
 \lambda_b&=\frac{1-x-S}{h-S}=\frac{h-y}{h-T}\in(0,1).
 \end{aligned}
\]
The second expressions give positivity, and $x<h$, $1-x<h$ give the
strict upper bounds in the first expressions.  Without the other inequality defining $\Omega$,
the segment containing the contact may be hidden inside the hull.

On $\Omega\cap(0,h)^2$, $C$ can add only a cap over $ae$, and $b$
only a cap over $DA$.  These caps and their opposites have disjoint
interiors.  Writing $t_+=\max\{t,0\}$, the hull area is
\begin{equation}
 \begin{aligned}
 \mathcal A(S,T)&=\Phi(S,T)+(\delta_C)_++(\delta_b)_+,\\
 \Phi(S,T)&=h^2+h(x+y)-ST+Tx+Sy,\\
 \delta_C&=S(1-2y)-xL,\qquad
 \delta_b=T(1-2x)-yL.
 \end{aligned}
 \label{eq:type-II-positive-parts}
\end{equation}
Here $\Phi$ is the core hexagon's shoelace area and $\delta_C,\delta_b$ are the
signed total areas of the two opposite cap pairs.  The equalities
$\delta_C=0$ and $\delta_b=0$ describe contacts on the two \emph{outer}
edges $ae$ and $DA$, respectively.  They are distinct from the
collinear middle-chain contacts $m_C=0$ or $m_b=0$.
Both outer contacts lie in relative edge interiors. Indeed, when $\delta_C=0$, we have $S>x$ and
$C=a+\frac{2x}{S+x}(e-a)$. When $\delta_b=0$, we have $T>y$ and
$b=D+\frac{T-y}{T+y}(A-D)$.

\begin{samepage}
\begin{lemma}[Interior witness minima]
\label{lem:type-II-local-minima}
Under \eqref{eq:type-II-chamber}, assume $x,y<1/2$ and fix $p$.
Suppose $\mathcal A$ has a local minimum with $0<S,T<h$ and
$m_C,m_b>0$. If the minimum is at most $\AP(h)$, then both outer
contacts occur and
\begin{equation}
 \delta_C=\delta_b=0,\qquad
 S_0=\frac{xL}{1-2y},\qquad T_0=\frac{yL}{1-2x}.
\label{eq:type-II-double-contact}
\end{equation}
\end{lemma}
\end{samepage}

\begin{proof}
If $\delta_C$ and $\delta_b$ are both nonzero, their signs are locally fixed
and the area is $-ST$ plus an affine function.  For sufficiently small
$t\ne0$,
\[
 \mathcal A(S+t,T+t)+\mathcal A(S-t,T-t)
 =2\mathcal A(S,T)-2t^2,
\]
contradicting minimality.

Suppose $\delta_C=0$ and $\delta_b\ne0$. Then $S=S_0>x$, as
observed above. If $\delta_b<0$, the derivative with respect to $T$
is $x-S<0$, which is impossible at a minimum. If $\delta_b>0$, that
derivative is $1-x-S$, so minimality forces $S=1-x$.
Keep this value and increase $T$ to $h$. Along the whole segment,
$\delta_C=0$, $\delta_b>0$, and
\[
 \begin{aligned}
 m_C&=(h-1+x)(h+y-1)+(h-T)(1-2x)>0,\\
 m_b&=(h-1+x)(h-y)>0.
 \end{aligned}
\]
The area is independent of $T$ in \eqref{eq:type-II-positive-parts}.
Continuity of the actual hull area gives the same value at $T=h$,
where Lemma~\ref{lem:type-II-outer} bounds it below by $\AP(h)$.
Equality would also hold for the contained one-pair hull, forcing
$x=y=t_h$. But then $\delta_C=0$ gives $S=h$, contrary to
$S=1-x<h$. Thus this flat family has area strictly greater than
$\AP(h)$. Interchanging coordinates treats the other one-contact case.
\end{proof}

The area threshold in Lemma~\ref{lem:type-II-local-minima} is essential.
For example, take $h=7/10$, $p=(1/3,2/5)$ and $(S,T)=(2/3,11/20)$.
Here $m_C,m_b>0$ and $\delta_C=0<\delta_b$. In a neighbourhood
of this point the area is constant along $S=2/3$ and the one-sided
slopes in $S$ are $y-T<0$ and $1-y-T>0$.
This gives a local minimum with just one outer contact, of area
$111/100>49/45=\AP(h)$.

The actual hull area is continuous on the closed square and agrees
with \eqref{eq:type-II-positive-parts} on $\Omega\cap(0,h)^2$.
It attains a minimum on the compact set $\Omega$, which contains $(h,h)$. On the square boundary, Lemma~\ref{lem:type-II-outer} gives
$\Gfun$ or $\AP$. In the open square with $m_C=0$ or $m_b=0$,
Lemma~\ref{lem:middle-contact} gives $\Bfun$.
Every other minimizer has an open neighborhood in $\Omega$ and falls
under Lemma~\ref{lem:type-II-local-minima}. Only a feasible simultaneous
outer-contact point still needs an estimate. This uses neither convexity
of $\Omega$ nor a secondary choice among minimizers.

\subsection{The simultaneous outer-contact estimate}

We first compare $x$ and $y$ at fixed sum, and then estimate the resulting
function of that sum.
The inequalities $S_0,T_0\le h$ imply
\[
 Lx\le h(1-2y),\qquad Ly\le h(1-2x).
\]
Adding them and retaining $s\ge h$ gives
\begin{equation}
 h\le s\le s_+:=\frac{2h}{4h-1}<1.
 \label{eq:type-II-s-interval}
\end{equation}
Moreover,
\[
 \frac32-h-s_+=-\frac{(2h-1)(4h-3)}{2(4h-1)}\ge0,
\]
so $2h+2s-3\le0$ throughout this interval.  Put $\Delta=x-y$.
Substitution of \eqref{eq:type-II-double-contact} into
\eqref{eq:type-II-positive-parts} gives
\[
 \Phi_0(s,\Delta)=h^2+hs-
 \frac{(s^2-\Delta^2)L(2h+2s-3)}{4((1-s)^2-\Delta^2)}.
\]
For $z=\Delta^2$,
\[
 \frac{\partial\Phi_0}{\partial z}
 =-\frac{(2s-1)L(2h+2s-3)}{4((1-s)^2-z)^2}\ge0.
\]
The denominator is positive for $0\le z\le\Delta^2$, since
$(1-s)^2-\Delta^2=(1-2x)(1-2y)>0$.  Hence
\[
 \mathcal A(S_0,T_0)=\Phi_0(s,\Delta)\ge\Phi_0(s,0)=:\phi_h(s).
\]
This calculation does not require a deformation through feasible
polygons. We shall see that the comparison value itself is attained
at the same $h$ and $s$ (Lemma~\ref{lem:middle-candidates}).

Direct differentiation and endpoint substitution give
\[
 \phi_h''(s)=-\frac{L(4hs+2h-3)}{2(1-s)^4}<0,
 \qquad
 \phi_h(h)=\AH(h),\quad\phi_h(s_+)=\AP(h).
\]
The strict sign follows from $h,s\ge2/3$, which gives
$4hs+2h-3\ge1/9$.  A concave function on an interval is bounded below
by the smaller endpoint value, so
\[
 \mathcal A(S_0,T_0)\ge\min\{\AH(h),\AP(h)\}.
\]
At $h=3/4$, the interval consists of one point and the same endpoint
value applies.  In fact, $S_0,T_0<h$ would give $s<s_+=h$, so no
simultaneous-contact point lies in the open support square at this
endpoint. All denominators above remain positive.

For $2/3<h<3/4$, the derivative with respect to $\Delta^2$ is strictly
positive, so equality forces $\Delta=0$. Strict concavity then forces
$s=h$ or $s=s_+$. In the open support square $S_0,T_0<h$ gives $s<s_+$.
Thus equality there requires
\begin{equation}
 s=h,\qquad x=y=h/2,\qquad S_0=T_0=c_h,\qquad P=\CH(h),
 \label{eq:type-II-interior-equality}
\end{equation}
with $\AH(h)=\min\{\AH(h),\AP(h)\}$. The outer caps vanish, so the
actual hull is the displayed candidate.

\subsection{The family joining the two candidates}

At $x=y=s/2$ the two contact equations in
\eqref{eq:type-II-double-contact} give the same witness parameter.
This provides a geometric interpretation of the whole graph of
$\phi_h$, including the endpoint where two witnesses coincide.

\begin{lemma}[A family with prescribed minima]
\label{lem:middle-candidates}
For $h\le s\le s_+=2h/(4h-1)$ let
\begin{equation}
 t=s/2,\qquad u=\frac{(2h-1)t}{1-2t},\qquad
 K_s=\conv\{\pm(t,t),\pm(h,-u),\pm(-u,h)\}.
 \label{eq:contact-family}
\end{equation}
Then
\[
 w(K_s)=2h,\qquad \mu_2(K_s)=1,\qquad \area K_s=\phi_h(s).
\]
The endpoints are $K_h=\CH(h)$ and $K_{s_+}=\CP(h)$.
\end{lemma}

\begin{figure}[tbp]
\centering
\includegraphics[width=\linewidth]{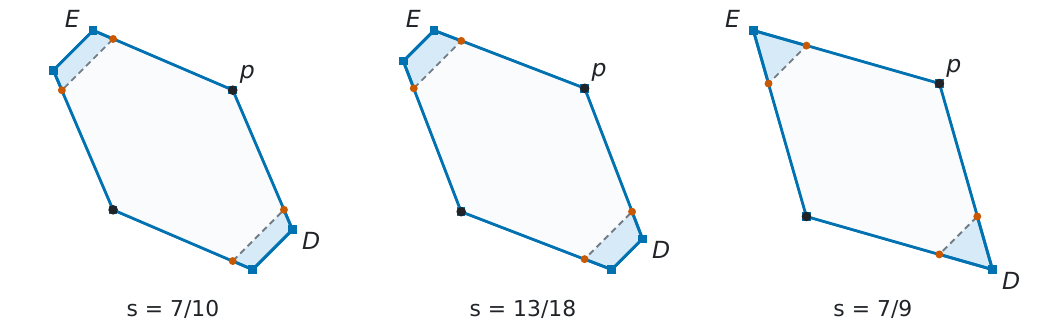}
\caption{At $h=7/10$ the two endpoint bodies have area $49/45$.
The intermediate hexagon has area $12383/11250$. The dashed segments complete the boundary of the inscribed tile.}
\label{fig:contact-family}
\end{figure}

\begin{figure}[tbp]
\centering
\includegraphics[width=.91\linewidth]{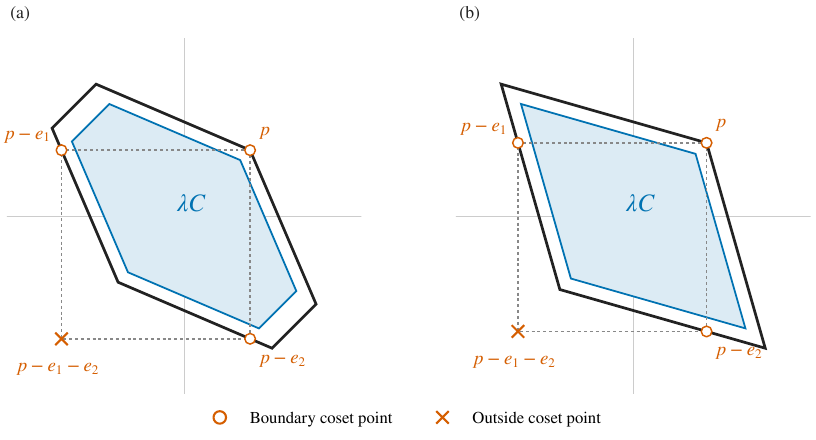}
\caption{The four differences $p-z$ at the endpoints $\CH$ (left)
and $\CP$ (right). Three are on the boundary and one lies outside.
The inner outline represents a smaller dilate.}
\label{fig:covering-coset}
\end{figure}

\begin{proof}
Put $p=(t,t)$, $D=(h,-u)$ and $E=(-u,h)$. We have $p\in\mathcal F$,
$h/2\le t\le t_h<1/2$ and $0<u\le h$, with $u=h$ precisely at
$s=s_+$. For $u<h$ the counterclockwise vertices are
$D,p,E,-D,-p,-E$. Indeed, $D,p,E$ uniquely maximize $X_1,X_1+X_2,X_2$,
respectively, since $s\ge h>h-u$. Their order follows from their
quadrants and $\det(E,-D)=h^2-u^2>0$. At $u=h$ we delete the repeated
labels $E=-D$ and $-E=D$.

Let $\lambda=(1-2t)/(h-t)$. Then $0<\lambda\le1$ since $t\ge1-h$.
Using $u+t=2t(h-t)/(1-2t)$ gives
\[
 p-e_1=(1-\lambda)(-p)+\lambda(-D),\qquad
 p-e_2=(1-\lambda)(-p)+\lambda(-E).
\]
Thus $H_p\subset K_s$, with $p,p-e_1,p-e_2$ on its boundary.
The three distinguished half-widths are $h,h,s$. All others are
at least one by Lemma~\ref{lem:kernel-widths}, so $w(K_s)=2h$.

The tile gives $\mu_2(K_s)\le1$. If $p-z\in\operatorname{int}K_s$
for some $z\in\Z^2$, the coordinate bounds $|X_i|\le h$ force
$z\in\{0,e_1,e_2,e_1+e_2\}$. The first three differences lie on
the boundary. The last has absolute coordinate sum $2-s>s$.
Consequently every smaller positive dilate misses the coset
$p+\Z^2$, proving $\mu_2(K_s)=1$ (Figure~\ref{fig:covering-coset}).

By the shoelace formula and the definition of $u$,
\[
 \area K_s=h^2+2ht+2tu-u^2=\phi_h(s).
\]
At $s=h$ we have $u=c_h$, and at $s=s_+$ we have $t=t_h$ and $u=h$.
In particular, at $h=3/4$ the family consists of the single body
\begin{equation}
 \CH(3/4)=\CP(3/4)=\conv\{\pm(3/8,3/8),\pm(3/4,-3/4)\}.
 \label{eq:middle-endpoint-parallelogram}
\end{equation}
\end{proof}

For $h<3/4$, strict concavity excludes equality at every
$h<s<s_+$, even at the crossing
(Figure~\ref{fig:contact-family}). For $s<s_+$ the two witnesses
are distinct and $K_s$ is a hexagon. At $s=s_+$ a single opposite
pair witnesses both coordinate directions, giving a parallelogram.

\subsection{The Type II bound and equality cases}

\begin{theorem}[Two deficient directions]
\label{thm:type-II}
Every Type~II relaxed polygon satisfies
\[
 \area P\ge\min\{\AH(h),\AP(h)\}.
\]
The bound also holds on replacing either or both strict inequalities
$x,y>1-h$ in \eqref{eq:type-II-chamber} by equality.
\end{theorem}

\begin{proof}
The coordinate boundaries and outer sectors are covered by
Lemmas~\ref{lem:one-pair} and~\ref{lem:type-II-outer}.
The remaining configurations either have a middle-chain contact, handled
by Lemma~\ref{lem:middle-contact}, or lie in $\Omega$.
Minimizing on $\Omega$ and applying Lemma~\ref{lem:type-II-local-minima}
reduces the bound to an already estimated boundary point, an area greater
than $\AP$, or the simultaneous outer-contact estimate.
The comparisons \eqref{eq:B-AH} and \eqref{eq:G-AP} make each bound at
least $\min\{\AH,\AP\}$.

If one deficiency inequality becomes equality, the polygon is of
Type~I and Lemma~\ref{lem:type-I} applies.  If both become equalities,
then $x=y=1-h$ and $x+y\ge h$ force $h=2/3$ and
$p=(1/3,1/3)$.  Here the kernel area is $1=\AH(2/3)$.
\end{proof}

\begin{proposition}[Equality for Type II]
\label{prop:type-II-equality}
Let $2/3<h<3/4$, and let $P$ be a Type~II relaxed polygon.
Equality in Theorem~\ref{thm:type-II} holds precisely when $P$ is a lattice
image of $\CH(h)$ with $h\le7/10$, or of $\CP(h)$ with $h\ge7/10$,
with both alternatives allowed at $h=7/10$.
\end{proposition}

\begin{proof}
Suppose $\area P=\min\{\AH(h),\AP(h)\}$.
Deleting nondeficient witness pairs does not change $P$, by the area
bound just proved and equality of areas under inclusion.
Use the representative \eqref{eq:type-II-chamber}.
The strict comparisons $\Bfun>\AH$ and $\Gfun>\AP$ exclude coordinate
boundaries, the corresponding outer sectors, and middle-chain contacts.
In a remaining outer sector, Lemma~\ref{lem:type-II-outer} forces
$\area P=\AP(h)$ and equality for its contained one-pair hull, giving
$P=\CP(h)$.
Otherwise the witnesses lie in the open support square with $m_C,m_b>0$.
The area bound makes this configuration a local minimum for its fixed
kernel, so Lemma~\ref{lem:type-II-local-minima} forces both outer contacts.
The equality conditions \eqref{eq:type-II-interior-equality} give
$P=\CH(h)$. The candidate comparison \eqref{eq:AH-AP} gives the stated
ranges, and Lemma~\ref{lem:middle-candidates} verifies the converse.
\end{proof}

\section{A shadow-system reduction with fixed width witnesses}
\label{sec:structure}

In Type~III we fix all three pairs of width witnesses and move the
kernel. We first restrict the witnesses to open segments where they
are exposed vertices. The choice of an extreme minimizing parameter
will then leave only two possible interior hulls, a hexagon and an
octagon.

\subsection{Natural support segments}
By \eqref{eq:type-parameter-ranges}, Type~III requires $h>2/3$
and $p\in\operatorname{int}\mathcal D_h$, where $\mathcal D_h$ is
the closed triangle in \eqref{eq:structure-domain}.

\begin{figure}[htbp]
\centering
\includegraphics[width=\linewidth]{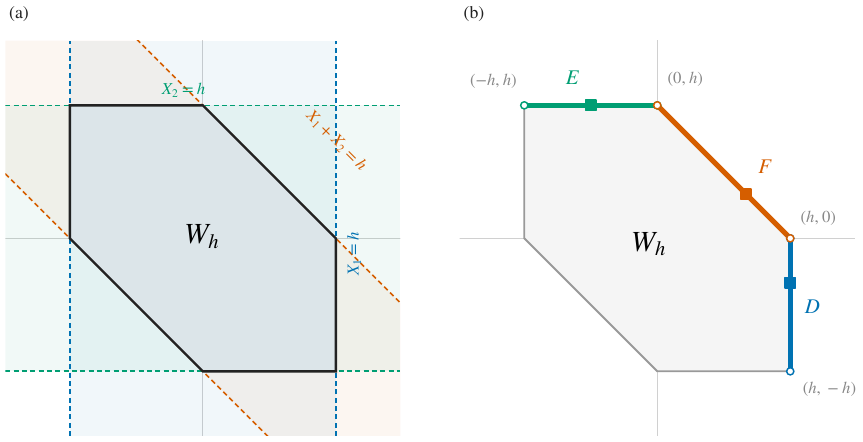}
\caption{The three natural support segments are edges of the strip
hexagon $W_h$.  The Type~III kernel lies inside all three width strips.}
\label{fig:natural-segments}
\end{figure}

The three width constraints define the strip hexagon
\begin{equation}
 W_h=\{X\in\R^2:|X_1|\le h,\ |X_2|\le h,\ |X_1+X_2|\le h\}.
 \label{eq:natural-strip-hexagon}
\end{equation}
The kernel of a Type~III polygon lies in its interior.  We call the
intersection of a positive width-level line with $W_h$ its
\emph{natural support segment}.  As shown in Figure~\ref{fig:natural-segments}, these are the edges
\[
 [(h,-h),(h,0)],\qquad [(-h,h),(0,h)],\qquad [(0,h),(h,0)],
\]
parametrized respectively by
\[
 D=(h,-T),\qquad E=(-S,h),\qquad F=(U,h-U),
 \qquad 0\le S,T,U\le h.
\]

For instance, $D=F=(h,0)$ witnesses two directions when $T=0$ and $U=h$.  Such shared witnesses lie at segment
endpoints or outside $W_h$.  The next estimate handles these cases as
well as all witnesses outside the natural segments.  Only afterwards
will the remaining width-level lines be shown to support the actual hull.

\begin{lemma}[Cross-sector estimate]
\label{lem:cross-sector}
Let $P$ be a Type~III relaxed polygon.  If one of its three width witnesses
lies outside the relative interior of its natural support segment, then
\[
 \area P\ge\Gfun(h)=h(3-2h).
\]
\end{lemma}

\begin{proof}
By Lemma~\ref{lem:kernel-symmetry}, it suffices to consider a witness
$z=(h,t)$ on the first width-level line.  Put
$A=(x,y)$, $b=(1-x,-y)$, and $C=(x,y-1)$.
If $t\ge0$, the triangle with base $[b,A]$ and apex $z$ lies outside the
kernel.  Together with its opposite it contributes at least
\[
 -\det(A-b,z-b)
 =y(2h-1)+(1-2x)t\ge(2h-1)(1-h)
\]
to the area.  If $t=-\eta\le-h$, use instead the opposite caps over
$[C,b]$ and its reflection.  Their total area is at least
\[
 -\det(b-C,z-C)
 =(2h-1)(1-x-y)+(\eta-h)(1-2x)
 \ge(2h-1)(1-h).
\]
In each case the two cap interiors and the kernel interior are disjoint.
Since $\area H_p=1$, the asserted bound follows from
$1+(2h-1)(1-h)=h(3-2h)$.
\end{proof}

For the remainder of this section fix
\begin{equation}
 q=(S,T,U)\in(0,h)^3,\qquad
 Q=\conv\{\pm D,\pm E,\pm F\},
 \label{eq:structure-supports}
\end{equation}
retain the kernel labels $A,B,C,a,b,c$ of Section~\ref{sec:reduction},
and write
\[
 d=-D,\quad e=-E,\quad f=-F.
\]
We call $D,E,F,d,e,f$ the \emph{support labels}, and call a
label \emph{strict} if its position is a vertex of the actual convex
hull.  An \emph{actual edge} is an edge after collinear nonvertex labels
have been removed.

If $p\in\operatorname{int}\mathcal D_h$, the six support labels are
strict.  Indeed, $D,E,F$ are respectively the unique maximizers of
$X_1,X_2,X_1+X_2$ on $\conv(Q,H_p)$. The kernel half-widths are strictly
less than $h$, and every other support label satisfies the corresponding
strict comparison.  Their opposites are the unique minimizers.

There are no labelled collisions in this interior domain.  A kernel label
cannot equal a support label, since the latter attains one of the levels
$\pm h$ and the former lies strictly between the corresponding levels.
The support labels are distinct by their unique-extremum properties.
Two different kernel labels could coincide only at
\[
 p\in\left\{0,\frac{e_1}{2},\frac{e_2}{2},e_1,
                   \frac{e_1+e_2}{2},e_2\right\},
\]
as follows by comparing $p-u$ and $-(p-v)$ for
$u,v\in\{0,e_1,e_2\}$.  None of these parameters is in
$\operatorname{int}\mathcal D_h$.  Consequently a nonvertex label on the
boundary lies in the relative interior of a unique actual edge.

\subsection{A contact principle for finite shadow families}

The selection step has a formulation independent of the lattice.
Fix $w_i\in\R^2$ and $\lambda_i\in\R$, and put
\[
 v_i(p)=w_i+\lambda_i p,\qquad
 P_p=\conv\{v_1(p),\ldots,v_N(p)\},\qquad F(p)=\area P_p.
\]
Every parameter line gives a shadow system.  We first describe the local
constraints that preserve its actual contacts.  The labels in each
contact form are fixed by the configuration at $p_0$.

\begin{lemma}[Local preservation of actual contacts]
\label{lem:local-actual-contacts}
Suppose that the labels at $p_0$ are distinct and $P_{p_0}$ is
two-dimensional.  For each nonvertex label $z$ on an actual edge
$[X,Y]$ oriented counterclockwise, put
\[
 g_z(p)=\det\bigl(z(p)-X(p),Y(p)-z(p)\bigr),\qquad
 \mathcal N(p_0)=\operatorname{span}\{\nabla_p g_z\}.
\]
Each $g_z$ is affine.  In a sufficiently small neighbourhood of $p_0$,
the parameters having the same strict vertex labels, edge-contact
assignments, and order of labels on each edge are precisely
\[
 \bigcap_z\{g_z=0\}.
\]
This set has local dimension $2-\dim\mathcal N(p_0)$, and $F$ is affine
on it.  The span of an empty collection is $\{0\}$.
\end{lemma}

\begin{proof}
The quadratic part of every three-label determinant is a multiple of
$\det(p,p)=0$, so the contact forms are affine.
List the strict vertices at $p_0$ as $V_1,\ldots,V_m$ counterclockwise.
Relative to each edge, every other strict vertex lies strictly on its
inner side.  These finitely many strict determinant inequalities persist
locally, so the same labels form a strictly convex polygon in the same
order.  An initially interior label remains interior.  A contact label
stays on its assigned edge when $g_z=0$ and remains strictly between its
endpoints.  The order of several contacts on one edge also persists,
since all labels at $p_0$ are distinct.  Thus the full hull equals the
polygon with vertices $V_i(p)$ on the stated common zero set.
Conversely, the contact assignments require these equations.

All the affine equations pass through $p_0$, giving the stated dimension.
The shoelace formula on this set is
\[
 F(p)=\frac12\sum_{i=1}^m\det(V_i(p),V_{i+1}(p)),\qquad V_{m+1}=V_1.
\]
Its quadratic terms vanish for the same reason, proving affinity.
\end{proof}

The gradients are taken in the parameter plane. A permanent contact
has zero gradient, and proportional gradients contribute only one
independent restriction.

Convexity alone does not force a minimum onto the boundary of a
parameter domain. The additional fact we need is that, at an interior
minimum, any direction preserving all contacts gives a segment of
minimizers. We call $\dim\mathcal N(p_0)$ the \emph{contact rank}.

\begin{proposition}[Contact selection in a finite shadow family]
\label{prop:finite-shadow-contact}
The function $F$ is continuous, convex, and finite piecewise affine on
$\R^2$.  Let $D\subset\R^2$ be compact and convex with nonempty interior.
Assume that the labels are distinct and $P_p$ is two-dimensional for
$p\in\operatorname{int}D$.  Its minimizer set on $D$ has an extreme
point, and every such point $p_*$ satisfies
\[
 p_*\in\partial D\quad\text{or}\quad\dim\mathcal N(p_*)=2.
\]
If the labels occur in fixed opposite pairs $v_{\bar i}(p)=-v_i(p)$,
then $P_{p_*}$ has at most $N-4$ vertices whenever $p_*\in\operatorname{int}D$.
\end{proposition}

\begin{proof}
Continuity is standard for finite convex hulls.  Along a line
$p=p_0+t\theta$, the velocities are $\lambda_i\theta$.
Lemma~\ref{lem:parallel-motion} gives convexity on every parameter line,
and hence joint convexity.

For the piecewise affine assertion, discard labels that coincide
identically.  All three-label determinants are affine.  Their nonconstant zero lines,
together with the nontrivial coordinate-equality lines for pairs of
labels, form a finite arrangement.  Within each open cell the strict
vertex word is fixed, and the shoelace formula is affine.  If every
three-label determinant vanishes identically, $F$ is identically zero.
Continuity extends the affine formulas to cell closures, proving the
piecewise affine assertion.

The minimizer set is nonempty, compact, and convex, so it has an extreme
point $p_*$. If $p_*\in\operatorname{int}D$ has contact rank less than two,
choose $0\ne u\in\mathcal N(p_*)^\perp$.
Lemma~\ref{lem:local-actual-contacts} preserves all actual contacts along
$p_*+tu$ for both signs of small $t$, and makes the area affine there.
Its minimum at $t=0$ forces it to be constant, contradicting extremality.

A nonvertex label belongs to at most one actual edge.  Opposite contacts
have the same equation, since $\det(-a,-b)=\det(a,b)$.
Rank two therefore requires at least two nonstrict opposite pairs,
leaving at most $N-4$ strict vertices.
\end{proof}

We apply this principle to the twelve labels with fixed
$q=(S,T,U)$.  Their coefficients are $1,-1,0$, and their distinctness
in $\operatorname{int}\mathcal D_h$ was established above.  Write
\begin{equation}
 \Phi_q(p)=\area\conv(Q,H_p),\qquad p\in\mathcal D_h.
 \label{eq:structure-functional}
\end{equation}
The parameter $p$ moves $A,B,C$ together, their opposites in reverse,
and none of the supports. The triangle $\mathcal D_h$ includes its
edges, where at least one deficiency disappears.

\subsection{Selection of a terminal configuration}

\begin{proposition}[Fixed-support terminal reduction]
\label{prop:terminal-reduction}
For every $q\in(0,h)^3$, the minimum of $\Phi_q$ on $\mathcal D_h$
is attained, and every extreme point $p_*$ of its minimizer set
satisfies at least one of the following conditions.
\begin{enumerate}[label=\textup{(\arabic*)}]
 \item $p_*\in\partial\mathcal D_h$.
 \item $H_{p_*}\subset Q$.
 \item $\conv(Q,H_{p_*})$ is an octagon. One kernel pair consists of
       vertices. The other two pairs lie in relative interiors of
       actual edges and give independent contact equations.
\end{enumerate}
In the first case, $\conv(Q,H_{p_*})$ contains a relaxed polygon with
at most two deficient directions.
\end{proposition}

\begin{proof}
If $h=2/3$, the domain is a singleton and conclusion~\textup{(1)} holds.
Deleting the witnesses leaves the Type~0 kernel $H_{(1/3,1/3)}$.
Assume $h>2/3$ and let $p_*$ be any extreme point of the minimizer set
\[
 \mathcal M_q=\{p\in\mathcal D_h:
             \Phi_q(p)=\min_{\mathcal D_h}\Phi_q\}.
\]
Such a point exists by Proposition~\ref{prop:finite-shadow-contact}.

If $p_*\in\partial\mathcal D_h$, at least one of the kernel half-widths
$1-x,1-y,x+y$ equals $h$.  Delete the additional support pairs in all
nondeficient directions.  The remaining polygon is contained in the
original hull and has Type~0, I, or II.  Its kernel still covers the plane.
Outside the three distinguished directions and their negatives,
every nonzero integer direction has kernel half-width at least one
by Lemma~\ref{lem:kernel-widths}.  This proves the boundary assertion.

Suppose now that $p_*\in\operatorname{int}\mathcal D_h$.
Proposition~\ref{prop:finite-shadow-contact} gives contact rank two and
at most eight strict vertices.

The six support labels are strict vertices. Thus at most one opposite
kernel pair is strict. Let $k\le1$ be the number of such pairs.
If $k=0$, every vertex is a support label, giving
$\conv(Q,H_{p_*})=Q$ and conclusion~(2).

If $k=1$, the six support vertices and the strict kernel pair
give an octagon. The two remaining pairs each contribute at most
one independent contact equation. Rank two forces both pairs to be
on actual edges and their gradients to be independent.
\end{proof}

\subsection{Boundary order with edge contacts}
The octagon in Proposition~\ref{prop:terminal-reduction} has eight
vertices but all twelve labels on its boundary. List the labels in
counterclockwise order, retaining the four collinear contacts. This
does not change the shoelace sum, since for $z\in[X,Y]$ we have
\[
 \det(X,z)+\det(z,Y)=\det(X,Y).
\]
In this list a label has positive turn exactly when it is a vertex.
For consecutive labels $X,Y,Z$, the turn at $Y$ means $\det(Y-X,Z-Y)$.
At an edge contact the turn vanishes.

\begin{lemma}[Boundary orders]
\label{lem:natural-state-catalogue}
Let $p\in\operatorname{int}\mathcal D_h$ and $q\in(0,h)^3$.
If all twelve labels lie on the boundary, then up to the symmetries
of Lemma~\ref{lem:kernel-symmetry} their counterclockwise order is one of
\begin{align}
 &C,D,b,F,A,E,c,d,B,f,a,e &&\text{(coherent)},\label{eq:coherent-boundary-word}\\
 &e,C,b,D,F,A,E,c,B,d,f,a &&\text{(mixed)}.\label{eq:mixed-boundary-word}
\end{align}
In a coherent order the kernel and support labels alternate.
\end{lemma}

\begin{proof}
The support vertices lie in counterclockwise order
$d,f,e,D,F,E$ on the six sides of $W_h$.  For $a,B,C$ use the respective reference vertices
$f,d,e$. Assign a minus sign if the label lies in the gap just
before its reference vertex and a plus sign for the gap just after.
Opposite labels receive the same sign. Write these signs as $\sigma_A,\sigma_B,\sigma_C$, respectively. They record positions,
including contacts on edges. The possible labels in three successive
gaps are
\begin{equation}
\begin{array}{c|c}
 \text{gap}&\text{possible labels in order}\\ \hline
 d\longrightarrow f & B\ (\sigma_B=+),\quad a\ (\sigma_A=-)\\
 f\longrightarrow e & a\ (\sigma_A=+),\quad C\ (\sigma_C=-)\\
 e\longrightarrow D & C\ (\sigma_C=+),\quad b\ (\sigma_B=-).
\end{array}
\label{eq:structure-gap-table}
\end{equation}
The other three gaps follow by central symmetry.

To prove that this list is exhaustive, use radial projection from the
origin, which preserves the cyclic order of the boundary of a convex body
containing the origin in its interior.  The inequalities
\begin{align*}
 \det(d,a)&=hy+Tx>0,&
 \det(a,e)&=hx+Sy>0,\\
 \det(E,B)&=h(1-x)-Sy>0,&
 \det(B,f)&=(1-x)(h-U)+Uy>0,\\
 \det(f,C)&=U(1-x-y)+hx>0,&
 \det(C,D)&=h(1-y)-Tx>0
\end{align*}
put the rays of $a,B,C$ in the respective two-edge angular intervals
$d\to e$, $E\to f$, and $f\to D$.  These intervals have angle less than
$\pi$, since
\[
 \det(d,e)=h^2-ST>0,\quad
 \det(E,f)=S(h-U)+hU>0,\quad
 \det(f,D)=h^2-U(h-T)>0.
\]
Each ray meets the boundary only once. Since the labels are distinct,
a boundary label cannot lie on the ray of its reference vertex.
It therefore belongs to exactly one of the two gaps.
If two kernel labels occupy the same gap, their order is fixed by
\[
 \det(B,a)=y>0,\qquad
 \det(a,C)=x>0,\qquad
 \det(C,b)=1-x-y>0.
\]
It follows that the triple $(\sigma_A,\sigma_B,\sigma_C)$
determines the order of all twelve labels.

The symmetries in Lemma~\ref{lem:kernel-symmetry} act on the triples of signs
by
\begin{equation}
 \begin{aligned}
 \rho(\sigma_A,\sigma_B,\sigma_C)
   &=(\sigma_C,\sigma_A,\sigma_B),\\
 \tau(\sigma_A,\sigma_B,\sigma_C)
   &=(-\sigma_A,-\sigma_C,-\sigma_B),
 \end{aligned}
 \label{eq:structure-state-action}
\end{equation}
where negation exchanges $+$ and $-$. Indeed, $R$ preserves orientation
and sends $(a,B,C)$ to $(-B,C,-a)$ with reference vertices $(-d,e,-f)$
in the transformed configuration. The reflection $J$ reverses orientation
and interchanges the second and third pairs.
The corresponding support changes are
\[
 \rho(S,T,U)=(h-T,U,h-S),\qquad
 \tau(S,T,U)=(T,S,h-U).
\]
A constant triple is equivalent to $(+,+,+)$. Every nonconstant
triple is equivalent to $(+,-,+)$ by cyclic permutation and, if
necessary, reflection. Reading \eqref{eq:structure-gap-table} gives
\eqref{eq:coherent-boundary-word} and \eqref{eq:mixed-boundary-word},
respectively.
\end{proof}

\begin{figure}[!htbp]
\centering
\includegraphics[width=.96\linewidth]{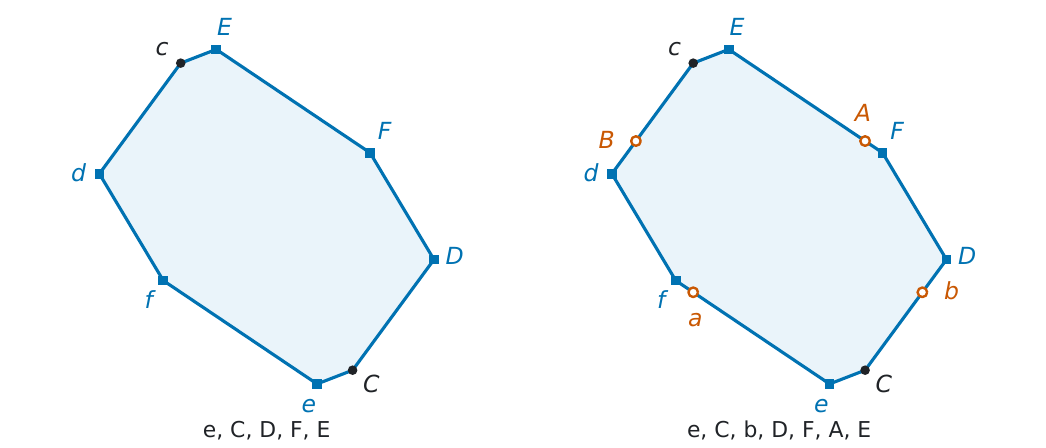}
\caption{The same octagon with its vertices alone (left) and with the four
edge contacts (right). The lists trace the half-boundary from $e$ to $E$.
Open circles indicate zero turns.}
\label{fig:marked-octagon}
\end{figure}

In particular, no perturbation is needed to use the two orders at an
octagon. Figure~\ref{fig:marked-octagon} illustrates the distinction
between the list of vertices and the full boundary order.

\section{Area estimates for the terminal configurations}
\label{sec:terminal-areas}

A boundary parameter in Proposition~\ref{prop:terminal-reduction}
is covered by Section~\ref{sec:lower-deficiency}. For an interior
choice we estimate the support hexagon by projecting the kernel
triangle, and the octagon by reading its full boundary order.

\subsection{The support hexagon}

\begin{lemma}[Support hexagon]
\label{lem:support-hexagon}
Let $2/3\le h\le3/4$ and
\[
 Q=\conv\{\pm(h,-T),\pm(-S,h),\pm(U,h-U)\},
 \qquad 0\le S,T,U\le h.
\]
If $H_p\subset Q$ for some F\'ary kernel, then $\area Q\ge\AH(h)$.
\end{lemma}

\begin{proof}
Put $L=2h-1$.  For $0<S,T,U<h$, the three pairs of opposite edges of $Q$
have the following normals $n_i$ and support constants $c_i$.
\[
\begin{array}{c|c}
 n_i&c_i\\\hline
 (h-T,S-h)&h^2-ST\\
 (h-U+T,h-U)&h(h-U)+UT\\
 (U,S+U)&h(S+U)-SU.
\end{array}
\]
Substituting the six support labels verifies $|n_i\cdot z|\le c_i$,
with equality at the corresponding adjacent labels.  These closed
inequalities persist on the boundary of the parameter cube, even if a
normal and its support constant both vanish.

For $n=(n_1,n_2)$, the values on $p,p-e_1,p-e_2$ differ by
$0,n_1,n_2$.  Containment of these points and their opposites therefore
requires
\[
 2c\ge\max\{0,n_1,n_2\}-\min\{0,n_1,n_2\}.
\]
Figure~\ref{fig:support-projection} illustrates this projection test.

\begin{figure}[htbp]
\centering
\includegraphics[width=\linewidth]{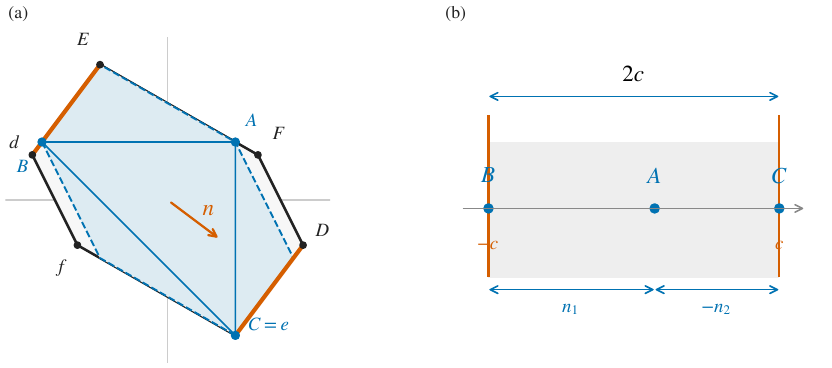}
\caption{Projection of the kernel triangle onto an edge normal of $Q$.
The span of the three projected labels is independent of $p$ and cannot
exceed $2c$.  This gives a necessary condition for $H_p\subset Q$.}
\label{fig:support-projection}
\end{figure}

Applied to the table, this gives the necessary conditions
\begin{align}
 g_1&=L(2h-S-T)-2(h-S)(h-T)\ge0,\notag\\
 g_2&=L(h-U+T)-2(h-U)T\ge0,\notag\\
 g_3&=L(S+U)-2SU\ge0.
 \label{eq:support-necessary-conditions}
\end{align}
These necessary conditions alone will give the area bound.
The shoelace identity, extended to degenerate edges by continuity, is
\begin{equation}
 \area Q=c_1+c_2+c_3
 =\frac{3h}{2}+\frac12(g_1+g_2+g_3).
 \label{eq:support-area-g}
\end{equation}

The projection conditions have eliminated $p$.  We now put the three
constraints in a common form and express the area bound in terms of their
sum.  Use cyclic indices and set
\[
 \xi_1=S,\quad \xi_2=h-T,\quad \xi_3=h-U,\quad
 k=\frac{1-L}{L}\in[1,2],
\]
\[
 a_i=\frac{1-2\xi_i}{L}\in[-1,k+1],\qquad
 b_i=a_i(k-a_{i+1}),\qquad
 \eta=\frac{(k^2-2)^2}{k^2}.
\]
Direct substitution gives, with the indicated indices,
\[
 g_i=\frac{L^2}{2}(1-b_i),\qquad b_i\le1.
\]
Writing $\Sigma=b_1+b_2+b_3$, the area formula becomes
\[
 \area Q-\AH(h)=\frac{L^2}{4}(2+\eta-\Sigma).
\]
Thus it remains to show
\begin{equation}
 \Sigma\le2+\eta.
 \label{eq:support-scalar-bound}
\end{equation}
We prove \eqref{eq:support-scalar-bound} for arbitrary real $a_i$
satisfying $b_i\le1$. This enlargement lets us reach two equalities
without separating the sign patterns of the $a_i$.

If some $b_i\le0$, then $\Sigma\le2$. For $k=1$ or $2$ we have
$\eta=1$ and the assertion is immediate. Assume $1<k<2$ and all
$b_i>0$. If all three products are less than one, replace
$(a_1,a_2)$ by $(a_1+v,a_2-v)$, leaving $a_3$ fixed. Then
\[
 \Sigma(v)-\Sigma(0)=(a_1-a_2)v+v^2.
\]
Choose the sign of $v$ so that the linear term is nonnegative.
The sum increases strictly until some product reaches zero or one.
This occurs at a finite value of $v$, since $b_1(v)$ has leading
term $v^2$. Reaching zero settles the estimate. Otherwise we may
assume $b_1=1$ by cyclic relabelling.

If only $b_1=1$, keep $a_1,a_2$ fixed. We have
\[
 b_2=a_2(k-a_3),\quad b_3=a_3(k-a_1),\quad
 \Sigma=1+ka_2+(k-a_1-a_2)a_3.
\]
The first two expressions have nonzero slopes since both products
are positive. Hence we may vary $a_3$ in a direction in which
$\Sigma$ does not decrease until one of them reaches zero or one.
For later use, if the slope of $\Sigma$ is zero, then
$a_1+a_2=k$ and $1=b_1=a_1^2$. The choice $a_1=-1$ gives
$\Sigma=1+k(k+1)>3$, which is impossible. For $a_1=1$ we have
\[
 2+\eta-\Sigma=(k-2)^2(k+1)/k^2>0.
\]

It remains to consider two products equal to one. Renumber cyclically
so that $b_1=b_3=1$. Writing $t=a_1$, we obtain
\begin{equation}
 a_2=k-\frac1t,\qquad a_3=\frac1{k-t},\qquad
 b_2=k^2-\frac{k^2-1}{t(k-t)}.
 \label{eq:support-two-active}
\end{equation}
Since $b_2\le1$ and $k>1$, we have $t(k-t)>0$. The inequality
$t(k-t)\le k^2/4$ now gives
\[
 b_2\le k^2-4+4/k^2=\eta
\]
with equality precisely at $t=k/2$. This proves
\eqref{eq:support-scalar-bound} and the area estimate.
\end{proof}

\begin{lemma}[Equality for the support hexagon]
\label{lem:support-hexagon-equality}
Let $2/3<h\le7/10$, and let $Q$ satisfy the hypotheses of
Lemma~\ref{lem:support-hexagon}. If $\area Q=\AH(h)$, then, after one
of the kernel symmetries, one has
\[
 (S,T,U)=(c_h,c_h,h/2),\qquad Q=\CH(h).
\]
Moreover, the only parameter $p\in\mathcal F$ for which $H_p\subset Q$
is $p=(h/2,h/2)$ in these coordinates.
\end{lemma}

\begin{proof}
Here $3/2\le k<2$ and $\eta>0$, so equality in
\eqref{eq:support-scalar-bound} requires all $b_i>0$. With no
product equal to one the first variation strictly increases the sum.
With just one equality the second variation either strictly increases
it or has zero slope, which gave a strict bound. Thus two products
equal one and \eqref{eq:support-two-active} forces $t=k/2$.
The tuple is a cyclic permutation of $(k-2/k,2/k,k/2)$.

Since $h=(k+2)/(2(k+1))$, reversing the scalar substitution gives
$(S,T,U)=(c_h,c_h,h/2)$ up to $\rho$.
For this tuple the second and third projection constraints are tight.
Their edge normals and support constants are
\[
 n_2=(h/2+c_h,h/2),\quad n_3=(h/2,h/2+c_h),\qquad
 c_2=c_3=\frac{h(h+c_h)}2.
\]
The span of the three kernel labels in each projection is exactly
$2c_i$. Containment of their opposites therefore forces
\[
 n_2\cdot p=c_2,\qquad n_3\cdot p=c_3.
\]
The normals have determinant $c_h(h+c_h)>0$. Subtraction gives $x=y$,
and substitution gives $x=y=h/2$.
\end{proof}

\subsection{The octagon and its edge contacts}

\begin{lemma}[Strictness at a terminal octagon]
\label{lem:terminal-octagon-strictness}
Let $2/3<h\le3/4$ and $q\in(0,h)^3$. Suppose that
$p\in\operatorname{int}\mathcal D_h$ is an extreme point of the
minimizer set of $\Phi_q$ on $\mathcal D_h$. If $P=\conv(Q,H_p)$
is an octagon, then $\area P>a_h$.
\end{lemma}

\begin{proof}
By Proposition~\ref{prop:terminal-reduction} all twelve labels lie
on the boundary and the two pairs of edge contacts give independent
equations. Apply Lemma~\ref{lem:natural-state-catalogue}. Put
\begin{equation}
 \alpha=x-(1-h),\quad \beta=y-(1-h),\quad
 \gamma=h-x-y,\quad L=2h-1.
 \label{eq:terminal-deficiencies}
\end{equation}
The three deficits are positive and sum to $3h-2\le L/2$.
In particular $L-2\alpha$ and $L-2\beta$ are positive.

\smallskip\noindent\emph{The coherent order.}
In \eqref{eq:coherent-boundary-word} the labels alternate.
Subtracting the shoelace sum of $H_p$ from that of $P$ and pairing
opposite triangles gives
\[
 \area P=1+\kappa_1+\kappa_2+\kappa_3,
\]
where
\[
 \kappa_1=\det(D-C,b-C),\quad
 \kappa_2=\det(E-A,c-A),\quad
 \kappa_3=\det(F-b,A-b).
\]
The decomposition in Figure~\ref{fig:coherent-caps} remains valid
when a kernel label lies on an edge.

\begin{figure}[htbp]
\centering
\includegraphics[width=\linewidth]{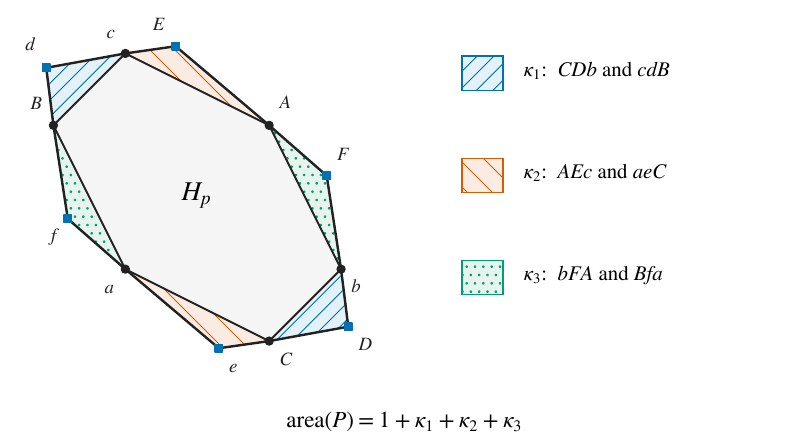}
\caption{The alternating order with twelve vertices. Each opposite pair
of triangles contributes $\kappa_i$ to the excess area over the tile.}
\label{fig:coherent-caps}
\end{figure}

Bilinearity gives
\begin{align*}
 \kappa_1&=\alpha+\det(b-D,A-b),\\
 \kappa_2&=\beta+\det(c-E,B-c),\\
 \kappa_3&=\gamma+\det(A-F,c-A).
\end{align*}
Each remainder uses three points in counterclockwise order on the convex
boundary and is nonnegative.  Hence
\[
 \area P\ge1+\alpha+\beta+\gamma=3h-1=\Bfun(h)>\AH(h)\ge a_h.
\]

\smallskip\noindent\emph{The mixed order.}
In \eqref{eq:mixed-boundary-word} the half-boundary from $e$ to $E$
is $e,C,b,D,F,A,E$. We shall use only the turns at the three kernel
labels. Direct expansion gives
\begin{align*}
 \omega_A&=\det(A-F,E-A)=S[U-(L-\beta)]-U\gamma,\\
 \omega_C&=\det(C-e,b-C)=Lx-\beta-(L-2\beta)S,\\
 \omega_b&=\det(b-C,D-b)=Ly-\alpha-(L-2\alpha)T.
\end{align*}
All three are nonnegative. Moreover,
\begin{equation}
 \omega_C+\omega_b>0.
 \label{eq:independent-mixed}
\end{equation}
Indeed, if both turns vanished, $C$ and $b$ would lie on the same
actual edge $[e,D]$. Since its endpoints are fixed, the contact forms
$\det(D-e,C-e)$ and $\det(D-e,b-e)$ have opposite gradients in $p$.
These two pairs would account for every edge contact, contradicting
rank two.

Set the last two turns equal to zero to obtain
\begin{equation}
 S_0=\frac{Lx-\beta}{L-2\beta},\qquad
 T_0=\frac{Ly-\alpha}{L-2\alpha}.
 \label{eq:mixed-cut-parameters}
\end{equation}
Writing $W=L-\alpha-\beta=1-h+\gamma$, we have
\[
 h-S_0=\frac{LW}{L-2\beta},\qquad h-T_0=\frac{LW}{L-2\alpha}.
\]
Thus $0<S\le S_0<h$ and $0<T\le T_0<h$.

\smallskip\noindent\emph{An affine comparison.}
For the fixed order the shoelace sum gives $\area P=\mathcal A(S,T,U)$,
where
\begin{equation}
 \mathcal A(S,T,U)=1+2h^2-h+(1-h)\gamma
 -(L-2\beta)S-(h-\alpha)T+U(T-\gamma).
 \label{eq:mixed-area}
\end{equation}
Regard $\mathcal A$ as a polynomial. Replacing $S$ by $S_0$ subtracts
exactly $\omega_C$, and the resulting expression is affine in $T$.
With $\theta=T/T_0$ and $V_j=\mathcal A(S_0,jT_0,U)$ for $j=0,1$,
we obtain
\begin{equation}
 \area P=\omega_C+(1-\theta)V_0+\theta V_1.
 \label{eq:mixed-combination}
\end{equation}
For the first endpoint, \eqref{eq:mixed-area} and \eqref{eq:G-AP} give
\[
 V_0=\Gfun(h)+2h\beta+\gamma(h-U)>a_h.
\]
It suffices to prove $V_1\ge a_h$. Indeed, if $\theta<1$ the strict
bound for $V_0$ has positive weight, and if $\theta=1$ then
$\omega_b=0$ and \eqref{eq:independent-mixed} gives $\omega_C>0$.
Only $V_1$ needs a geometric interpretation. No boundary order at
intermediate values of $S,T$ is needed.

\smallskip\noindent\emph{The endpoint hull.}
Keep $p,F$ fixed. Write
\[
 e_0=(S_0,-h),\quad E_0=-e_0,\quad D_0=(h,-T_0),\qquad
 Q_0=\conv\{\pm D_0,\pm E_0,\pm F\}.
\]
At the endpoint we have
\begin{align*}
 C&=\frac{L-2\beta}{L-\beta}\,e_0+
       \frac{\beta}{L-\beta}\,b,&
 b&=\frac{\alpha}{L-\alpha}\,C+
       \frac{L-2\alpha}{L-\alpha}\,D_0.
\end{align*}
All coefficients are positive and each pair sums to one. Thus
$e_0,C,b,D_0$ lie in this order on $[e_0,D_0]$, and
\[
 P_0:=\conv(Q_0,H_p)=\conv(Q_0,\pm A).
\]
The six support points remain exposed by their width directions.
Since $\omega_A\ge0$ and $U\gamma>0$, we have $U>L-\beta=x+\gamma$.
Consequently
\[
 \det(F,A)=(U-x-\gamma)(x+y)+\gamma y>0,\qquad
 \det(A,E_0)=hx+S_0y>0.
\]
Thus the ray of $A$ lies in the gap from $F$ to $E_0$, whose angle
is less than $\pi$. Also
\[
 \det(A-F,E_0-A)=\omega_A+(S_0-S)(U-x-\gamma)\ge0.
\]
Hence $A$ lies on $[F,E_0]$ or beyond it. In the latter case $A$ is
a vertex between $F$ and $E_0$, since both endpoints remain exposed.
By symmetry the same holds at $-A$. This verifies the full boundary
order at $P_0$, including collinear labels, and proves $V_1=\area P_0$.

\begin{figure}[tbp]
\centering
\includegraphics[width=.97\linewidth]{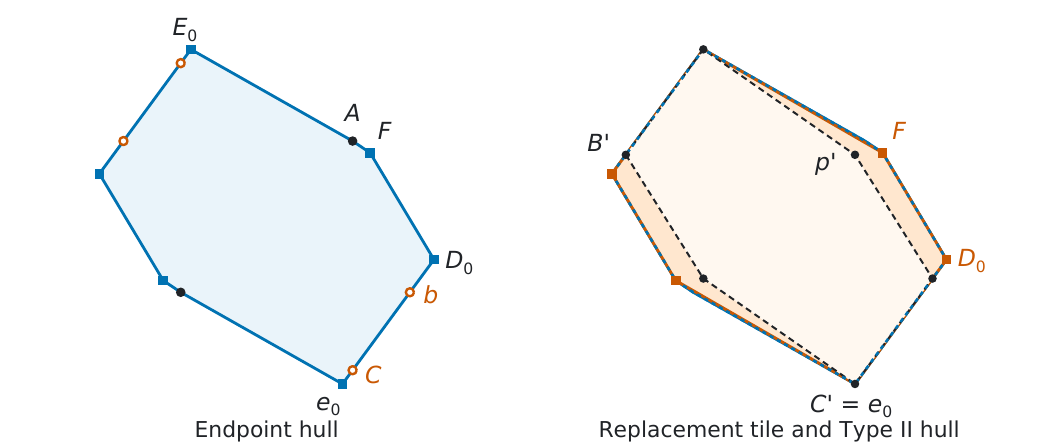}
\caption{The mixed octagon of Figure~\ref{fig:marked-octagon} at the
comparison endpoint (left). On the right, $B'=p'-e_1$ and
$C'=p'-e_2=e_0$. Adjoining $\pm D_0,\pm F$ to the dashed tile
gives the shaded Type~II polygon inside $P_0$.}
\label{fig:replacement}
\end{figure}

\smallskip\noindent\emph{Replacing the kernel.}
Interchanging coordinates sends the endpoint data
$(x,y,S_0,T_0,U)$ to $(y,x,T_0,S_0,h-U)$ by
\eqref{eq:mixed-cut-parameters}.
Thus for this comparison we may assume $\alpha\ge\beta$. We choose
the new kernel to supply the second width itself (Figure~\ref{fig:replacement}).
Put
\[
 p'=(S_0,1-h),\qquad
 \lambda=\frac{\beta(L-2\alpha)}{L-2\beta},\qquad
 \nu=\frac{L-2\alpha}{W}.
\]
Since $0<\lambda\le\beta<1/2$ and $0<\nu\le1$, the identities
\begin{align*}
 p'&=(1-\lambda-\beta)p+\lambda(p-e_1)+\beta(p-e_2),\\
 p'-e_1&=(1-\nu)E_0+\nu(-D_0),\qquad p'-e_2=e_0
\end{align*}
give $H_{p'}\subset P_0$. Furthermore,
\[
 S_0-(1-h)=\frac{L(\alpha-\beta)}{L-2\beta}\ge0,\qquad
 L-S_0=\frac{L\gamma+(1-L)\beta}{L-2\beta}>0.
\]
Thus $1-h\le S_0<L\le1/2$ and $S_0+1-h\ge2(1-h)\ge1/2$, so
$p'\in\mathcal F$. Its three kernel half-widths are
$1-S_0,h,S_0+1-h$. The third is strictly below $h$.
If $\alpha>\beta$ the first is also below $h$ and
$\conv(H_{p'},\pm D_0,\pm F)\subset P_0$ has Type~II.
In fact $\rho(p')=(h-S_0,S_0)$ lies on the edge $x+y=h$ in
\eqref{eq:type-II-chamber}. If $\alpha=\beta$, then $S_0=1-h$ and
$\conv(H_{p'},\pm F)$ has Type~I. In both cases
Lemma~\ref{lem:type-I} or Theorem~\ref{thm:type-II} yields
$V_1=\area P_0\ge a_h$. Equation~\eqref{eq:mixed-combination}
completes the proof.
\end{proof}

\subsection{The Type III bound}

\begin{theorem}[Three deficient directions]
\label{thm:type-III}
Every Type~III relaxed polygon satisfies $\area P\ge a_h$.
\end{theorem}

\begin{proof}
There is no Type~III parameter at $h=2/3$. A witness outside the
relative interior of its natural segment gives the claim by
Lemma~\ref{lem:cross-sector} and \eqref{eq:G-AP}. Otherwise fix $q$
and take an extreme point of the minimizer set in
Proposition~\ref{prop:terminal-reduction}. At a boundary parameter
we can retain a Type~I or II subpolygon, so the bound follows from
Section~\ref{sec:lower-deficiency}. At an interior parameter apply
Lemma~\ref{lem:support-hexagon} for the hexagon or
Lemma~\ref{lem:terminal-octagon-strictness} for the octagon.
The minimum of $\Phi_q$ is therefore at least $a_h$, which gives
the same bound at the original parameter.
\end{proof}

\section{Exact minima and the complete equality classification}
\label{sec:sharpness}

Lemma~\ref{lem:middle-candidates} gives the exact minima of both
middle candidates. We first identify the equality cases on the two
outer intervals. To finish the classification we then return from
the extreme points selected in Type~III to the original parameters.

\subsection{The outer intervals}

\begin{proposition}[Equality in the covering-area range]
\label{prop:left-outer-equality}
Let $1\le r\le4/3$ and put $h=r/2$.
Among origin-symmetric convex bodies satisfying $\mu_1(K)=1$ and
$\mu_2(K)=r$, all lattice-equivalence classes with $\area K=r^{-2}$
are represented, without repetition, by
\[
 \mathcal T_r(u)=r^{-1}H_{(1-h,u)},\qquad h/2\le u\le1-h.
\]
For $r=1$ these are parallelograms. For $1<r<4/3$ they are strict
hexagons. At $r=4/3$ the interval reduces to a single class,
represented by $(3/4)H_{(1/3,1/3)}$.
\end{proposition}

\begin{proof}
Suppose that $K$ attains $r^{-2}$ and set $C=rK$.
Then $C+\Z^2=\R^2$, $w(C)=r=2h$, and $\area C=1$.
Lemma~\ref{lem:fary-kernel} puts an inscribed $H_p$ in $UC$ for
some $U\in\GL(2,\Z)$ and $p\in\mathcal F$.
Both convex bodies have area one, so inclusion forces $UC=H_p$.

By Lemma~\ref{lem:kernel-widths}, the width condition becomes
\[
 \min\{1-x,1-y,x+y\}=h.
\]
These three half-widths sum to two. The kernel symmetries realize
all their permutations, so arrange them as
\[
 h\le b\le2-h-b.
\]
This is equivalent to $h\le b\le1-h/2$, with kernel parameter
$p=(1-h,1-b)$. Setting $u=1-b$ gives the stated family in $\mathcal F$.
Conversely, every displayed kernel tiles with area one and has width
$2h$. Its covering radius equals one since every smaller dilate has area
less than one and cannot cover by lattice translates.
Scaling by $r^{-1}$ gives the required minima and area.

It remains to check equivalence under all lattice transformations.
For a normalized kernel define
\[
 \mathcal S(H)=\{z\in\Z^2\setminus\{0\}:h_H(z)<1\},\qquad
 \mathcal E=\{\pm e_1,\pm e_2,\pm(e_1+e_2)\}.
\]
Except when $h=b=1/2$, all three displayed half-widths are strictly
less than one. Lemma~\ref{lem:kernel-widths} therefore gives
$\mathcal S(H_p)=\mathcal E$.
If two such kernels are lattice equivalent, the transpose of the
equivalence permutes $\mathcal E$, so it preserves their sorted
half-width triples. Thus their parameters $b$ agree.

The exceptional kernel is
$H_{(1/2,1/2)}=[-1/2,1/2]^2$.
It has $\mathcal S(H)=\{\pm e_1,\pm e_2\}$, with four rather than
six elements, and hence is not lattice equivalent to any other
parameter in the displayed interval.

The kernels are parallelograms when $h=1/2$, since $x=1/2$, and
strict hexagons otherwise, since $p\in\operatorname{int}\mathcal F$.
At $h=2/3$ the parameter interval is a singleton.
\end{proof}

\begin{proposition}[The classical right interval]
\label{prop:right-outer-equality}
Let $3/2\le r\le2$. Among origin-symmetric convex bodies with
$\mu_1(K)=1$ and $\mu_2(K)=r$, the equality $\area K=1/2$
holds if and only if $K$ is lattice-equivalent to
\[
 \frac12P_{2-r},\qquad
 P_a=\conv\{\pm(1,a),\pm(0,1)\}.
\]
\end{proposition}

\begin{proof}
The continuous periodic function
$x\mapsto\min_{z\in\Z^2}\|x-z\|_K$ attains its maximum $r$.
At a maximum point $x_0$, the translate $x_0+rK$ has no lattice
point in its interior. It has lattice width $r$ and area $r^2/2$.
The equality case of Averkov and
Wagner~\cite[Theorem~2.4\textup{(IV)}]{AverkovWagner2012}
therefore gives, up to a unimodular transformation, a translate
of $rP_\alpha/2$ for some $0\le\alpha<1$.
Comparing the unique centers of symmetry removes the total translation,
so $K$ is linearly unimodularly equivalent to $P_\alpha/2$.
The matrix
\[
 \begin{pmatrix}1&0\\1&-1\end{pmatrix}
\]
maps $P_\alpha$ to $P_{1-\alpha}$, so we may take
$0\le a\le1/2$.

We include a short proof of the radius formula
in~\cite[Lemma~6.1]{AverkovWagner2012}. Write
$\|(x,y)\|_{P_a}=|x|+|y-ax|$ and $d(t)=\operatorname{dist}(t,\Z)$.
By periodicity take $0\le x\le1$ and put $t=y-ax$. The distances
from $(x,y)$ to $\{0\}\times\Z$ and $\{1\}\times\Z$ are
$x+d(t)$ and $1-x+d(t+a)$. The triangle inequality on $\R/\Z$ gives
\[
 d(t)+d(t+a)=1-d(t-1/2)-d(t+a-1/2)\le1-d(a)=1-a .
\]
The smaller of the two distances is at most their average, hence at
most $1-a/2$. At $(1/2,1/2)$ both equal $1-a/2$, and every other
column is at distance at least $3/2$. Thus
\begin{equation}
 \mu_2(P_a)=1-a/2,\qquad r=\mu_2(P_a/2)=2-a.
 \label{eq:outer-parallelogram-radius}
\end{equation}
This determines $a=2-r$. Conversely, $\area P_a=2$ and
$h_{P_a}(m,n)=\max\{|m+an|,|n|\}$, so $w(P_a)=2$.
Hence $P_{2-r}/2$ has the required invariants at every such $r$.
\end{proof}

\subsection{Excluding equality in Type III}

\begin{proposition}[Strictness for Type III]
\label{prop:type-III-equality}
For $2/3<h<3/4$, every Type~III relaxed polygon satisfies
\[
 \area P>\min\{\AH(h),\AP(h)\}.
\]
\end{proposition}

\begin{proof}
Put $a_h=\min\{\AH(h),\AP(h)\}$ and suppose that $\area P=a_h$.
Since $\Gfun(h)>\AP(h)\ge a_h$, Lemma~\ref{lem:cross-sector}
places each witness in the relative interior of its natural support
segment. Thus $q\in(0,h)^3$, $p\in\operatorname{int}\mathcal D_h$
and $P=\conv(Q,H_p)\subset W_h$.

The lower bounds already proved on the closed parameter domain show
that $p$ minimizes $\Phi_q$ and its minimum is $a_h$.
Choose an extreme point $p_*$ of its compact convex minimizer set
and apply Proposition~\ref{prop:terminal-reduction}.
If $p_*$ were interior and its hull a support hexagon, then for
$h>7/10$ its area would be at least $\AH(h)>a_h$. For $h\le7/10$,
Lemma~\ref{lem:support-hexagon-equality} would force $p_*$ onto
$\partial\mathcal D_h$. The remaining interior case, an octagon at
$p_*$, is excluded by Lemma~\ref{lem:terminal-octagon-strictness}.
Therefore $p_*\in\partial\mathcal D_h$.

Deleting the witnesses in nondeficient directions gives a polygon
$R\subset P_*:=\conv(Q,H_{p_*})$ of Type~0, I, or II.
Type~0 cannot occur for $h>2/3$, and Type~I has area at least
$\Bfun(h)>a_h$. Hence $R$ is Type~II and
\[
 a_h\le\area R\le\area P_*=a_h.
\]
Equality of areas and inclusion give $R=P_*$.
Proposition~\ref{prop:type-II-equality} consequently makes $P_*$
lattice equivalent to $\CH(h)$ or $\CP(h)$.

The polygon $P_*\subset W_h$ still contains the three fixed witness pairs. Thus all three
distinguished half-widths of $P_*$ equal $h$. By
Lemmas~\ref{lem:kernel-widths} and~\ref{lem:middle-candidates},
the corresponding triples for $\CP(h)$ and $\CH(h)$ are
$(h,h,2t_h)$ and $(h,h,h)$, respectively. All other nonzero
integer directions, up to sign, have half-width at least one.
Since $2t_h>h$, the parallelogram has only two unoriented directions
of minimum half-width. Their number is invariant under lattice
equivalence, by $h_{UC}(z)=h_C(U^Tz)$ for $U\in\GL(2,\Z)$.

It follows that $h\le7/10$ and $P_*$ is a lattice image of $\CH(h)$.
Each of the six minimum-width directions of $\CH(h)$ exposes
a single vertex by \eqref{eq:hexagon-candidate}. The same holds for $P_*$,
since the supporting face of $UC$ in direction $z$ is the image under
$U$ of the supporting face of $C$ in direction $U^Tz$.
Each fixed witness must therefore be a vertex of $P_*$. Since $q\in(0,h)^3$,
the six witnesses are distinct and exhaust the six vertices. Hence
$Q=P_*$. Returning to $p$, we obtain
\[
 Q\subset P=\conv(Q,H_p),\qquad \area Q=\area P=a_h=\AH(h).
\]
Consequently $P=Q$ and $H_p\subset Q$.
Lemma~\ref{lem:support-hexagon-equality} now forces
$p\in\partial\mathcal D_h$, since the kernel symmetries preserve
this boundary. This contradicts the Type~III assumption.
\end{proof}

\subsection{Completion of both main theorems}

\begin{proof}[Proof of Theorems~\ref{thm:main} and~\ref{thm:equality}]
The covering-area and width--area bounds in
\eqref{eq:classical-envelope}, together with
Propositions~\ref{prop:left-outer-equality} and
\ref{prop:right-outer-equality}, prove both theorems on the outer
intervals, including their endpoints.

For $4/3<r<3/2$, put $h=r/2$ and $\widehat K=rK$.
Then $\mu_2(\widehat K)=1$, $w(\widehat K)=2h$, and
$\area\widehat K=r^2\area K$.
Proposition~\ref{prop:twelve-point-reduction}, after a lattice
transformation, gives a relaxed polygon $P\subset\widehat K$.
Type~0 is impossible for $h>2/3$. Lemma~\ref{lem:type-I},
\eqref{eq:B-AH}, and Theorems~\ref{thm:type-II} and
\ref{thm:type-III} give
\[
 \area\widehat K\ge\area P\ge\min\{\AH(h),\AP(h)\}.
\]
By Lemma~\ref{lem:middle-candidates}, both candidates have the exact
required minima. Their ordering in \eqref{eq:AH-AP} and the identities
\begin{equation}
 \frac{\AH(r/2)}{r^2}=\frac{5-3r}{4(2-r)^2},\qquad
 \frac{\AP(r/2)}{r^2}=\frac1{2r-1}
 \label{eq:rescaled-middle-areas}
\end{equation}
prove the middle branches and attainment.

If $K$ attains this bound, both area comparisons are equalities.
A proper inclusion of convex bodies with nonempty interior strictly
increases area, so $P=\widehat K$.
The strict inequality $\Bfun(h)>\AH(h)$ excludes Type~I, and
Proposition~\ref{prop:type-III-equality} excludes Type~III.
Proposition~\ref{prop:type-II-equality} therefore gives precisely
$K=r^{-1}U\CH(r/2)$ or $K=r^{-1}U\CP(r/2)$,
with the ranges stated in Theorem~\ref{thm:equality}.
At $r=7/5$ these classes are distinct, since they have six and four
vertices. This proves the complete classification.
\end{proof}

At the three junctions the areas are
\[
 M(4/3)=\frac9{16},\qquad M(7/5)=\frac59,\qquad M(3/2)=\frac12.
\]
At the first junction $\CH(2/3)=H_{(1/3,1/3)}$.
At the last, \eqref{eq:middle-endpoint-parallelogram} identifies the
middle candidates, and the unimodular matrix
$\left(\begin{smallmatrix}1&1\\1&0\end{smallmatrix}\right)$
maps $\CP(3/4)/(3/2)$ onto $P_{1/2}/2$.
Both outer junctions give Schnell's product value $3/4$.

\subsection{The product deficit and the ratio}

For an origin-symmetric planar convex body, put
\[
 r=\frac{\mu_2(K)}{\mu_1(K)},\qquad
 \delta(K)=\mu_1(K)\mu_2(K)\area K-\frac34.
\]
Write $\mathcal D(r)=rM(r)-3/4$ and
$d(r)=\operatorname{dist}(r,\{4/3,3/2\})$.
Theorem~\ref{thm:main} gives $\delta(K)\ge\mathcal D(r)$, with
equality attainable at every $r$.

The distance $d(r)$ measures only the position of the ratio. We can
determine its largest value under a bound on the product deficit.

\begin{corollary}[Optimal control of the ratio]
\label{cor:product-ratio-control}
For every $\varepsilon\ge0$,
\begin{equation}
 \max_{\delta(K)\le\varepsilon} d(r)=
 \begin{cases}
 4\varepsilon/(1+4\varepsilon),&0\le\varepsilon\le 1/44,\\
 1/12,&1/44\le\varepsilon\le 1/24,\\
 2\varepsilon,&1/24\le\varepsilon\le 1/4,\\
 1/2,&\varepsilon\ge 1/4.
 \end{cases}
 \label{eq:ratio-deficit-control}
\end{equation}
In particular, $d(r)\le 4\delta(K)/(1+4\delta(K))\le4\delta(K)$,
and the linear coefficient $4$ is optimal.
\end{corollary}

\begin{proof}
Write $d=d(r)$. On $[4/3,3/2]$ we have $0\le d\le1/12$. We claim
\[
 \mathcal D(r)\ge \frac{d}{4(1-d)},
\]
with equality at $r=3/2-d$ for every such $d$. Indeed, on
$[7/5,3/2]$ put $q=3/2-r\ge d$. Then
$\mathcal D(r)=q/(4(1-q))$. On $[4/3,7/5]$, $d=r-4/3$ and
\[
 \mathcal D(r)=d\,\frac{3(3/2-r)}{2(2-r)^2}
 \ge \frac5{12}d\ge\frac{d}{4(1-d)}.
\]
The factor multiplying $d$ decreases to $5/12$, as its derivative
is $3(1-r)/(2(2-r)^3)$. Thus the largest distance on the middle
interval is $\min\{1/12,4\varepsilon/(1+4\varepsilon)\}$.

On the left outer interval $\mathcal D(r)=3d/(4r)\ge d/2$.
On the right $\mathcal D(r)=d/2$ for all $0\le d\le1/2$.
The largest distance on the outer intervals is therefore
$\min\{1/2,2\varepsilon\}$. Both maxima are attained by
Theorem~\ref{thm:main}. Taking their larger value gives
\eqref{eq:ratio-deficit-control}. Since $d/2\ge d/(4(1-d))$ for
$d\le1/2$, the stated global inequalities follow. The first branch
as $\varepsilon\downarrow0$ proves optimality of the coefficient.
\end{proof}

\section*{Declaration of AI assistance}
GPT-6 Astra assisted with language improvement, proof refinement, and
figure design.

\end{document}